\documentclass[a4paper, 12pt]{amsart}
\usepackage[utf8]{inputenc}
\usepackage[T1]{fontenc}
\usepackage[british]{babel}
\usepackage{graphicx}
\usepackage{lmodern}
\usepackage[a4paper, margin=27mm]{geometry}
\usepackage{amsmath, amssymb, amsfonts}
\usepackage{enumitem}
\usepackage{float}
\usepackage{needspace}
\usepackage{xcolor}

\usepackage{tikz}
\usetikzlibrary{arrows.meta, decorations.pathreplacing}
\definecolor{sketchteal}{HTML}{006D77}
\definecolor{sketchochre}{HTML}{AD641B}
\definecolor{sketchgrey}{HTML}{62686D}
\tikzset{proof sketch/.style={
  x=1cm, y=1cm, font = \small, line cap=round, line join=round, 
  >={Stealth[length=5pt, width=4pt]}}, 
  sketch pole/.style={circle, fill=sketchteal, inner sep=0pt, 
    minimum size=5.5pt}, 
  sketch zero/.style={circle, draw=sketchochre, fill=white, 
    line width=1pt, inner sep=0pt, minimum size=5.5pt}}
\usepackage[colorlinks=true, linkcolor=blue, citecolor=blue, urlcolor=blue]{hyperref}
\newtheorem{theorem}{Theorem}[section]
\newtheorem{proposition}[theorem]{Proposition}
\newtheorem{lemma}[theorem]{Lemma}

\newtheorem{fact}[theorem]{Fact}
\theoremstyle{remark}
\newtheorem{remark}[theorem]{Remark}
\numberwithin{equation}{section}

\newcommand{\RR}{\mathbb R}
\newcommand{\ZZ}{\mathbb Z}
\newcommand{\degTwo}{\deg_2}

\begin{document}
\raggedbottom
\title[Two-ended minimal surfaces with least total curvature]{On the existence of two-ended minimal surfaces with least total curvature}

\author[R. Bardhan]{Rivu Bardhan}
\address{Department of Mathematics,  Shiv Nadar University,  Dadri 201314,  Uttar Pradesh,  India}
\email{rb212@snu.edu.in}

\author[I. Biswas]{Indranil Biswas}
\address{Department of Mathematics,  Shiv Nadar University,  Dadri 201314,  Uttar Pradesh,  India}
\email{indranil.biswas@snu.edu.in,  indranil29@gmail.com}

\author[S. Fujimori]{Shoichi Fujimori}
\address{Department of Mathematics,  Hiroshima University,  Higashihiroshima,  Hiroshima 739-8526,  Japan}
\email{fujimori@hiroshima-u.ac.jp}

\author[P. Kumar]{Pradip Kumar}
\address{Department of Mathematics,  Shiv Nadar University,  Dadri 201314,  Uttar Pradesh,  India}
\email{pradip.kumar@snu.edu.in}

\date{29th December 2026.}

\begin{abstract}
For every integer $g\geq 1$, we construct a complete conformal minimal immersion into $\mathbb{R}^3$ of a surface of genus $g$ with one catenoidal end and one Enneper-type end of order three. 
Its total absolute curvature is $4\pi(g+2)$, the least possible value for a two-ended surface of genus $g$. 
This answers a question of Fujimori and Shoda, existence was previously open for every odd genus $g\geq 3$. 
We deform a one-ended family of Weierstrass data to open a catenoidal end at a previously regular point. 
The deformed period problem is solved by proving compactness of the zero set of the one-ended period map and computing its degree modulo two.
\end{abstract}

\maketitle

\section{Introduction}
\label{sec:introduction}
Let $X\, \colon\, M \longrightarrow \RR^3$ be a complete conformal minimal
immersion of a connected Riemann surface,  with finite total curvature.  
Then $M=\overline M\setminus\{p_1,\dots,p_n\}$ for a compact Riemann
surface $\overline M$, and the Gauss map $G$ extends meromorphically
to $\overline M$.
Each $p_i\in\overline M$ corresponds to an end of the immersion. 
If $g\ge 0$ is the genus of $\overline M$ and $n\ge 1$ is the number of ends, we have 
$$ \int_M |K|\, dA \,  = \, 4\pi\deg G\, , \qquad
 \deg G \, \geq\, g + n-1\,.$$
Equality in the second inequality holds exactly when every end is
embedded; see \cite{osserman1964annals}, \cite{jorgemeeks1983}, and \cite{fujimoriangel2016}. By Schoen's theorem
\cite{schoen1983uniqueness},  every complete connected minimal surface of finite total curvature with two embedded ends is a catenoid.
Thus, a two-ended surface which is not a catenoid cannot have both ends
embedded,  so 
\begin{equation}\label{eq:sharp_curvature_bound}
 \deg G \, \geq\, g + 2\, , \qquad
  \int_M |K|\, dA \, \geq\, 4\pi(g + 2)\, .
\end{equation}
Fujimori and Shoda asked whether this bound is attained in every genus
\cite[Problem~1.7]{fujimoriangel2016}. Their Main Theorem~1 proves
existence in genus one and in every positive even genus. Their
Example~4.1,  attributed to Matthias Weber,  gives hyperelliptic data
with one catenoidal end and one Enneper-type end. For these data they
prove existence in genus one and report Weber's numerical solutions
in higher genus.
Thus existence remained open for every odd genus $g\geq 3$.

\medskip

We call a complete minimal immersion an \emph{Angel surface} if it has
finite total curvature and exactly two ends,  one catenoidal and one
Enneper-type end of order three \cite{weber2018vlog}. 
We construct Angel surfaces in every positive genus, and hence answer the question of Fujimori and Shoda affirmatively. 
For even genus, our surfaces differ from those of \cite{fujimoriangel2016}, whose two ends both have multiplicity two.

\begin{figure}[htbp]
\begin{center}
\begin{tabular}{ccc}
  \includegraphics[width=.30\linewidth]{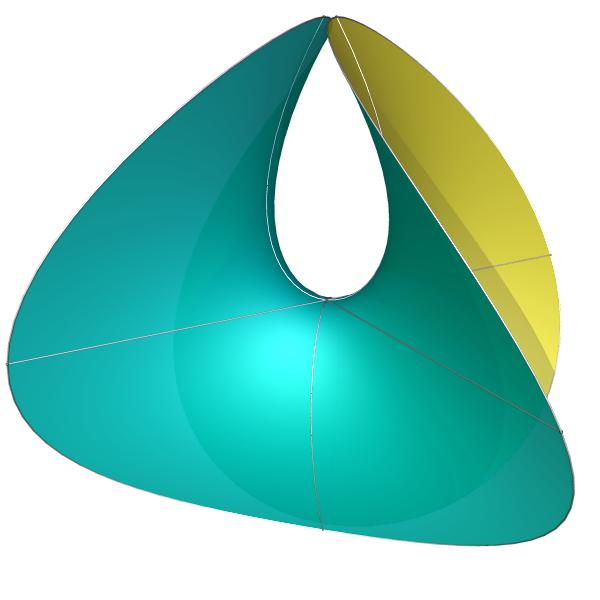}  & 
  \includegraphics[width=.30\linewidth]{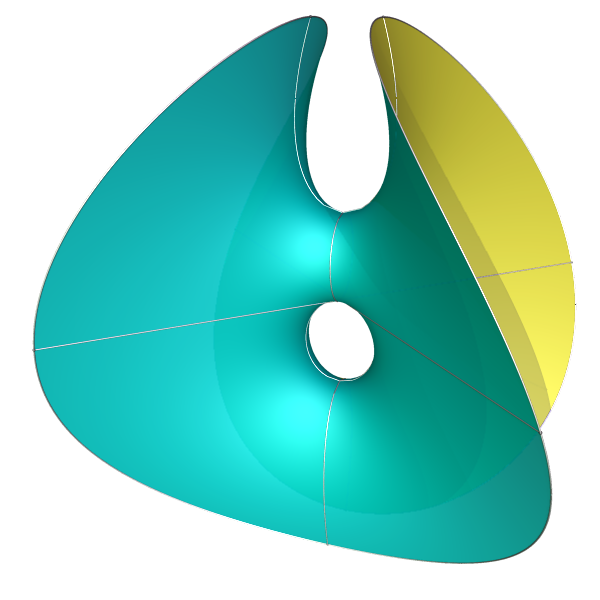}  & 
  \includegraphics[width=.30\linewidth]{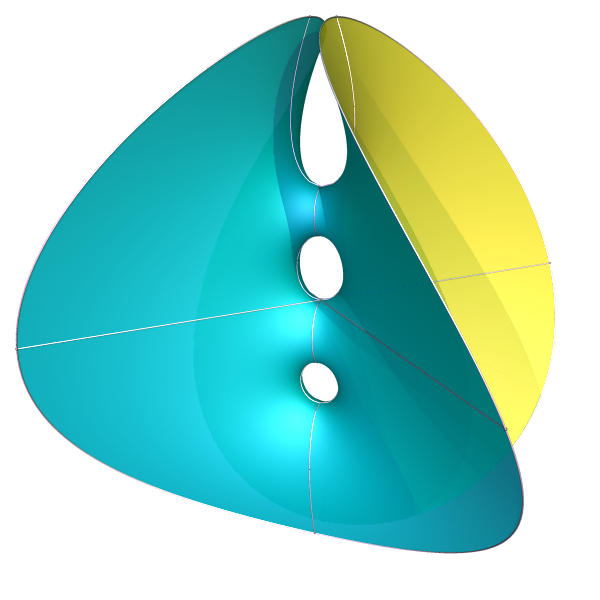} \\
 genus $0$  &  genus $1$  &  genus $2$
\end{tabular}
\caption{The Enneper surface (left) and Chen--Gackstatter surfaces of
genus $1$ (centre) and genus $2$ (right).}
\label{fg:enn}
\end{center}
\end{figure}

Chen and Gackstatter~\cite{chengackstatter1982} constructed one-ended examples of genus one and two.
Do Esp\'irito-Santo~\cite{espiritosanto1994} proved existence in genus three, using explicit numerical estimates, and Thayer~\cite{thayer1995} found numerical examples of genus up to $35$.
Existence in arbitrary genus was then proved by Sato~\cite{sato1996tohoku} and,  independently, 
by Weber and Wolf~\cite{weber1998minimal}. See Figure~\ref{fg:enn}.

These higher-genus
Chen--Gackstatter surfaces have one Enneper-type end and total curvature $-4\pi(g + 1)$. 
Weber and Wolf solve the period problem by matching the conformal structures of complementary polygonal domains.
Their later paper \cite{weber2002teichmuller} develops orthodisk and handle-addition constructions.

In earlier work \cite[Theorem~4.1 and Corollary~4.2]{bbfkHandles}, we
started with the genus-one Angel surface of Fujimori and Shoda and gave
sufficient conditions for adding a handle while preserving both end
types. These conditions remain to be verified even for the first handle.
The present proof is independent of that criterion and is
unconditional.

\begin{figure}
\begin{center}
\begin{tabular}{ccc}
  \includegraphics[width=.30\linewidth]{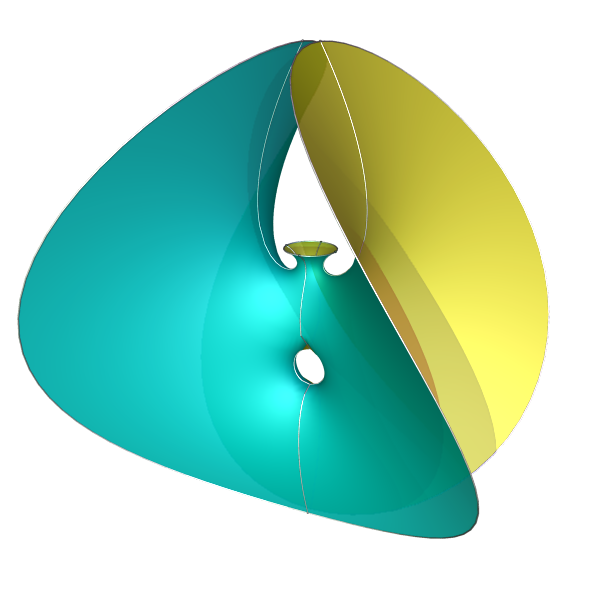}  & 
  \includegraphics[width=.30\linewidth]{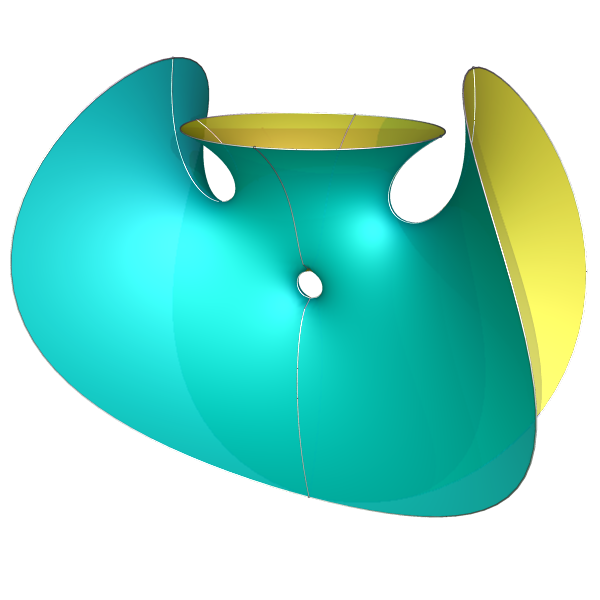}  & 
  \includegraphics[width=.30\linewidth]{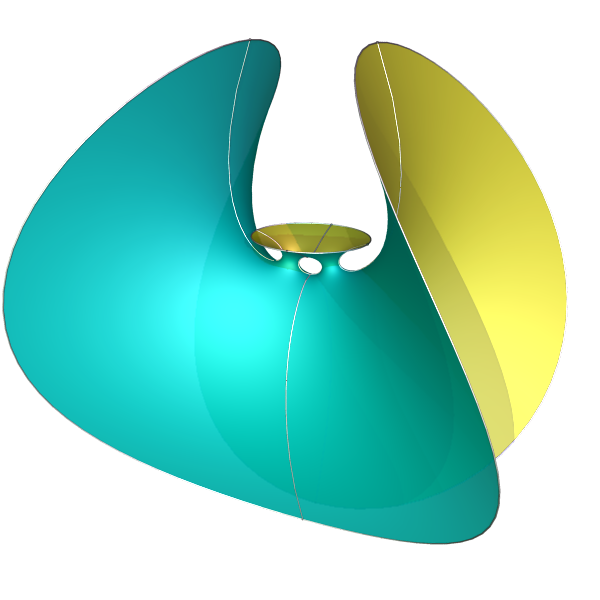} \\
 \multicolumn{3}{c}{genus $1$} \\
  \includegraphics[width=.30\linewidth]{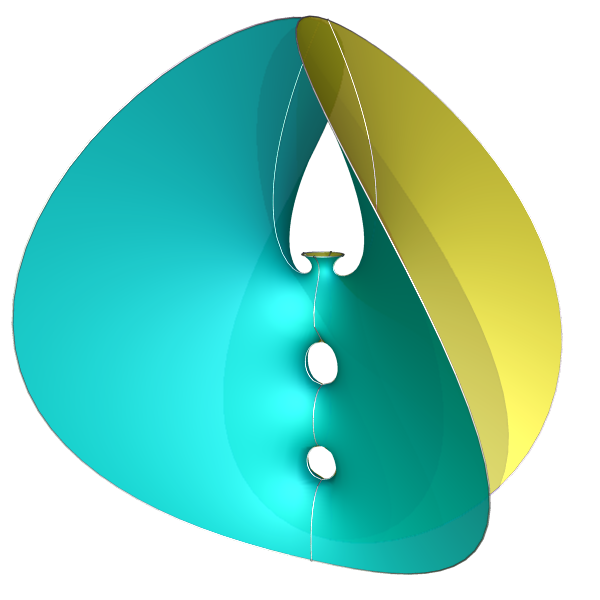}  & 
  \includegraphics[width=.30\linewidth]{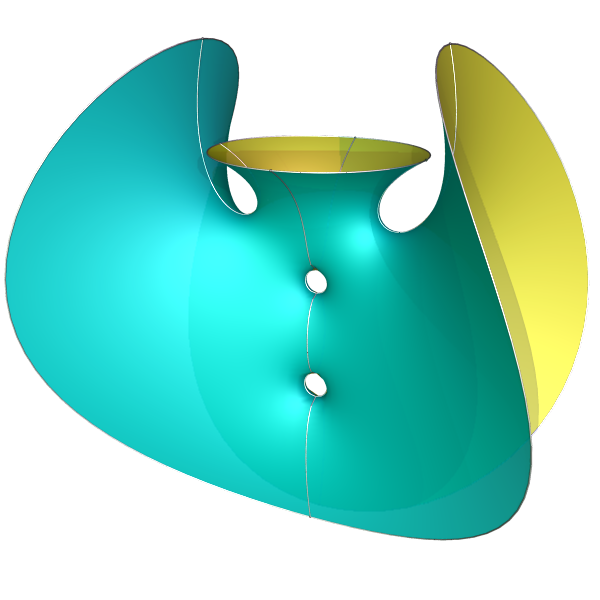}  & 
  \includegraphics[width=.30\linewidth]{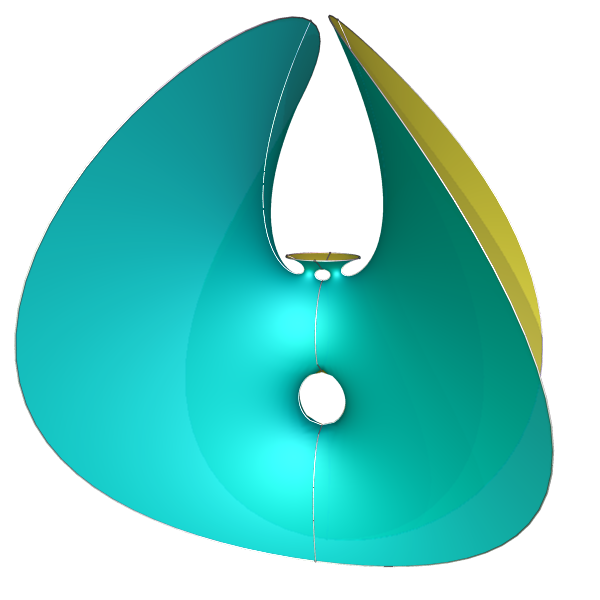} \\
 \multicolumn{3}{c}{genus $2$} \\
  \includegraphics[width=.30\linewidth]{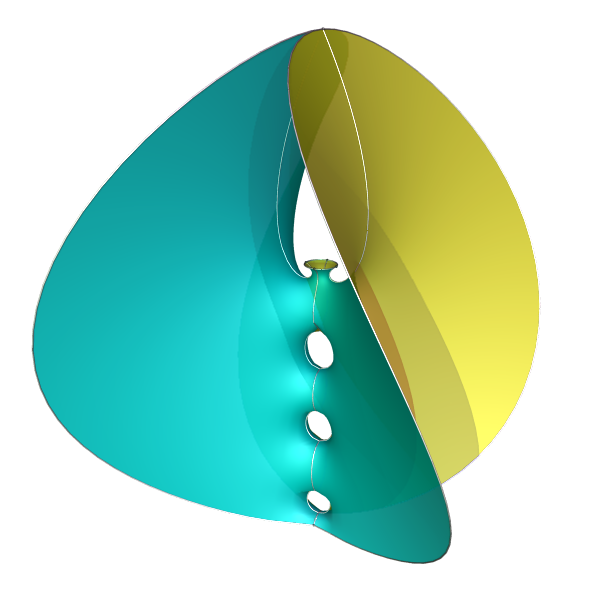}  & 
  \includegraphics[width=.30\linewidth]{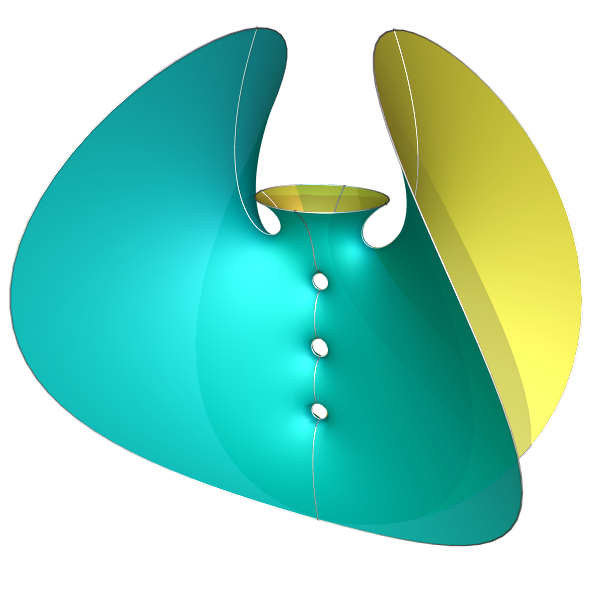}  & 
  \includegraphics[width=.30\linewidth]{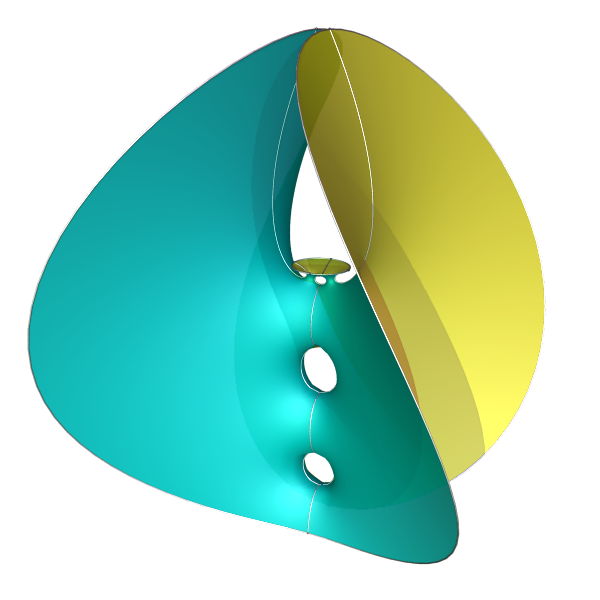} \\
 \multicolumn{3}{c}{genus $3$}
\end{tabular}
\caption{Numerical renderings of Angel surfaces of genera $1$,  $2$, 
and $3$ (top to bottom). In each row, the smallest positive branch
value $t_1$ in \eqref{eq:main_curve} is $10$,  $1$,  and $0.1$, 
respectively,  from left to right. See Theorem \ref{thm:main},  Remark \ref{remlimit}.}
\label{fg:angel}
\end{center}
\end{figure}

Here we fix the genus and start with a one-ended Chen--Gackstatter surface, for whose existence we give a new proof by a degree argument. 
We deform its Weierstrass data to open a catenoidal end at a previously regular point while preserving its Enneper-type end.  
The main theorem of this article is: 

\bigskip

\begin{theorem}
\label{thm:main}
For every integer $g\, \geq\, 1$,  there are real numbers
$0\, < \, t_1\, < \, \cdots\, < \, t_{2g}$ and $c\, > \, 0$ with the following
property. Let $\overline M$ be the smooth compactification of the double cover
of the Riemann sphere defined by
\begin{equation}\label{eq:main_curve}
 w^2\,  = \, z\, 
       \frac{\prod_{j=1}^g(z-t_{2j-1})}
            {\prod_{j=1}^g(z-t_{2j})}, 
\end{equation}
and let $P_0, \, P_ \infty$ be its points over $0, \,  \infty$.
The Weierstrass data
\begin{equation}\label{eq:main_data}
 G \,  = \, \frac{cw}{z + 1}\, , \qquad
 \eta \,  = \, \frac{z + 1}{z}\, dz
\end{equation}
define a complete conformal minimal immersion of
$M\,  = \, \overline M\setminus\{P_0, \, P_ \infty\}$ into $\RR^3$.
Its genus is $g$,  its end at $P_0$ is catenoidal,  its end at
$P_ \infty$ is of Enneper type and order three,  and its total curvature
is $-4\pi(g + 2)$,  so its total absolute curvature attains the bound in
\eqref{eq:sharp_curvature_bound}. 
See Figure~\ref{fg:angel}.
\end{theorem}

We use the Weierstrass representation

$$X \,  = \, \operatorname{Re} \int \Phi,  \qquad \Phi = 
 \left(\frac{G^{-1}-G}{2}, \, 
       \frac{i(G^{-1} + G)}{2}, \, 1\right)\eta\, .$$

For $X$ to be single-valued on $M$,  the real parts of the periods of each component of $\Phi$ must vanish along any loop in $H_1(M, \mathbb{Z})$.
This is called the period problem. 
The divisors determine regularity and the end orders.
It remains to solve the real period problem.
The vertical periods are always purely imaginary, since $\eta$ is pulled back from the $z$-sphere and has real residues.

\medskip

We normalise the finite branch points to an ordered
chamber $\mathcal B_g$ of dimension $2g-1$ and introduce a deformation
parameter $a$. At $a\,  = \, 0$ the point over zero is regular,  so only the
end at infinity remains. If $r_1$ denotes the smallest positive branch
value in these normalised coordinates,  the rescaling in the proof of
Theorem~\ref{thm:main} gives $t_1\,  = \, r_1/|a|$ for $a\, < \, 0$.

At $a=0$, the solutions of the period equations form the zero set of a real analytic map $\mathcal F_g\colon\mathcal B_g\to W_g$, where $W_g$ also has dimension $2g-1$ (see Subsection~\ref{sub:normalised}). 
For $a$ close to zero, the period equations are given in the same way by a map $\mathcal F_{g,a}$, defined on a neighbourhood of this zero set.
The existence of a zero of $\mathcal F_g$ does not by itself give zeros of $\mathcal F_{g,a}$, since the zero may be degenerate. We therefore study the whole zero set of $\mathcal F_g$ and its degree.

First, the zero set is compact (Theorem~\ref{thm:compact_zeros}).
Suppose that branch points collide along a sequence of zeros. 
A collision of an odd number of at least three consecutive branch points is excluded by the scaling of the two period integrals, and a collision of an even number by an integral identity together with a monotonicity argument.

Second, $\mathcal F_g$ has degree one modulo two on a neighbourhood of its zero set (Theorem~\ref{thm:full_degree}). 
The reflection $z\mapsto 1-z$ induces an involution of $\mathcal B_g$, and gap estimates inspired by Sato~\cite{sato1996tohoku} show that the restriction of $\mathcal F_g$ to its fixed locus has degree one. 
After an equivariant perturbation, the zeros off the fixed locus occur in pairs and do not contribute modulo two.

By homotopy invariance, $\mathcal F_{g,a}$ has a zero for every $a<0$ with $|a|$ sufficiently small. 
The argument requires neither uniqueness nor nondegeneracy of the zeros of $\mathcal F_g$.

\smallskip 

The paper is organised as follows: 
Section~\ref{sec:periods} formulates the normalised period problem and defines the period map. 
Although the existence of one-ended surfaces has been established by Sato \cite{sato1996tohoku} and Weber and Wolf \cite{weber1998minimal}, we provide a fresh treatment of this problem in Sections~\ref{sec:compactness} and \ref{sec:symmetric_degree}, since the deformation requires the compactness of the zero set and its degree, not only the existence of a solution.
Section~\ref{sec:compactness} establishes the compactness of the zero set of the one-ended period map. 
Section~\ref{sec:symmetric_degree} employs symmetry and Brouwer degree theory to prove the existence of solutions. 
Finally, Section~\ref{sec:construction} describes the deformation process used to construct two-ended minimal immersions, and discusses their geometric properties.

\section{Normalisation and the period problem}
\label{sec:periods}
Fix $g\, \geq\, 1$. We work in the ordered chamber
\begin{equation}\label{eq:branch_chamber}
 \mathcal B_g
 \,  = \, \{\rho\,  = \, (r_1, \, \ldots, \, r_{2g-1}):
                    0\, < \, r_1\, < \, \cdots\, < \, r_{2g-1}\, < \, 1\}, \ \  r_0\,  = \, 0, \ \ r_{2g}\,  = \, 1.
\end{equation}
For $\rho \in \mathcal B_g$,  put
\begin{equation}\label{eq:polynomials}
 f_1(z)\,  = \, \prod_{j=1}^g(z-r_{2j-1}), \qquad
 f_2(z)\,  = \, \prod_{j=1}^g(z-r_{2j}), \qquad
 F_2(z)\,  = \, zf_2(z).
\end{equation}
Let $\overline M_\rho$ be the smooth compactification of the curve
\begin{equation}\label{eq:polynomial_curve}
                         y^2\,  = \, zf_1(z)f_2(z).
\end{equation}
The projection $(z, \, y)\mapsto z$ is a two-sheeted branched cover of
the Riemann sphere with $2g + 2$ simple branch points
$r_0, \, \ldots, \, r_{2g}$ and $ \infty$. $\overline M_\rho$ has genus $g$. Denote the points over
$0$ and $ \infty$ by $P_0$ and $P_ \infty$,  respectively,  and put
$I_k\,  = \, (r_k, \, r_{k + 1})$ for $0\, \le \, k\, < \, 2g$.

\medskip

Choose the branch of $y\,  = \, \sqrt{zf_1(z)f_2(z)}$ that is positive
for $z\, > \, 1$,  and continue it through the upper half-plane.
For $0\, \leq\, k\, < \, 2g$,  lift $[r_k, \, r_{k + 1}]$ on this
sheet from left to right,  and return along the other sheet.
Denote the resulting closed curve by $\gamma_k$.
These $2g$ curves form a basis of
$H_1(\overline M_\rho;\, \ZZ)$.

As the branch points vary in $\mathcal B_g$,  we use
Gauss--Manin transport for these homology classes. The chamber is contractible, 
so this gives a marking throughout the family.

\medskip

For $a \in \RR$,  consider the meromorphic one-forms
\begin{equation}\label{eq:coefficient_one_forms}
 \alpha_\rho\,  = \, \frac{f_1}{y}\, dz, \qquad
 \beta_{a, \, \rho}\,  = \, \frac{(z-a)^2f_2}{zy}\, dz.
\end{equation}
The surface $\overline M_\rho$ in \eqref{eq:polynomial_curve} is
independent of $a$. Both forms are holomorphic away from
$P_0$ and $P_ \infty$,  and at $P_0$ and $P_ \infty$, their residues are zero.  
The involution $\iota(z, \, y)\,  = \, (z, \, -y)$
satisfies $\iota^*\alpha_\rho\,  = \, -\alpha_\rho$ and
$\iota^*\beta_{a, \, \rho}\,  = \, -\beta_{a, \, \rho}$.

We write
$$\sigma_k\,  = \, 
 \begin{cases}
  1,   &  k\ \text{even}, \\
  -i,   &  k\ \text{odd}, 
 \end{cases}$$
and set
\begin{equation}\label{eq:stieltjes_quotient}
          h_\rho(z)\,  = \, \frac{f_1(z)}{F_2(z)}.
\end{equation}
The zeros and poles of $h_\rho$ alternate along the real axis.
For our branch,  continuation from $x\, > \, 1$ gives
$$\frac{f_1(x)}{y(x)}\, dx
   \,  = \, \sigma_k\sqrt{|h_\rho(x)|}\, dx, 
 \qquad r_k\, < \, x\, < \, r_{k + 1}.$$
In particular, this form is real on $I_k$ when $k$ is even and
purely imaginary on $I_k$ when $k$ is odd.

At $a\,  = \, 0$,  we have
$$ \beta_{0, \, \rho}\,  = \, \frac{F_2}{y}\, dz, \qquad
 \alpha_\rho^2\,  = \, h_\rho(z)\, dz^2, \qquad
 \beta_{0, \, \rho}^2\,  = \, \frac{dz^2}{h_\rho(z)}.$$
Moreover,  $\alpha_\rho\beta_{0, \, \rho}\,  = \, dz^2$.  Hence 
$$\frac{F_2(x)}{y(x)}\, dx
   \,  = \, \overline{\sigma_k}\, 
       \frac{dx}{\sqrt{|h_\rho(x)|}}, 
 \qquad r_k\, < \, x\, < \, r_{k + 1}.$$

\medskip

At $a\,  = \, 0$,  both forms are holomorphic along $\gamma_k$.
The change of sheet and orientation on the return path implies that
each closed integral is twice the corresponding interval integral.
For real $a$,  define the closed half-periods by
\begin{equation}\label{eq:closed_half_periods}
 A_k(\rho)
   \,  = \, \frac{1}{2\sigma_k} \int_{\gamma_k}\alpha_\rho, 
 \qquad
 B_k(a, \, \rho)
   \,  = \, \frac{1}{2\overline{\sigma_k}}
            \int_{\gamma_k}\beta_{a, \, \rho}.
\end{equation}
For $a\, \ne\, 0$,  $\beta_{a, \, \rho}$ has a double pole at $P_0$.  
Therefore the  $\gamma_0$ period  of $\beta_{a,  \, \rho}$ is evaluated on $\widehat\gamma_0$.  
Here $\widehat \gamma_0$ is a deformation of $\gamma_0$ that avoids $P_0$ and represents the same homology class on $\overline M_\rho$. Since the residue at $P_0$ vanishes, this is independent of the chosen loop.

At $a\,  = \, 0$,  we  can compute the period along the lifts of the real interval,  and we have 
\begin{equation}\label{eq:positive_interval_periods}
 A_k(\rho)
   \,  = \,  \int_{r_k}^{r_{k + 1}}
               \sqrt{|h_\rho(x)|}\, dx, 
 \qquad
 B_k(0, \, \rho)
   \,  = \,  \int_{r_k}^{r_{k + 1}}
               \frac{dx}{\sqrt{|h_\rho(x)|}}.
\end{equation}

Each $r_j$ is a simple zero or pole of $h_\rho$. Hence
$|h_\rho(x)|^{\pm1/2}\,  = \, O(|x-r_j|^{-1/2})$ near endpoints
of $I_k$. Both integrals in
\eqref{eq:positive_interval_periods} are  finite and
positive.

\begin{lemma}
\label{lem:analytic_periods}
The functions $A_k:\mathcal B_g \to \RR$ and
$B_k:\RR\times\mathcal B_g \to \RR$ in
\eqref{eq:closed_half_periods} are real analytic.
For every compact $K \subset \mathcal B_g$,  there are
$m_K\, > \, 0$ and $\varepsilon_K\, > \, 0$ such that
\[
 A_k(\rho)\, \ge\, m_K, \qquad B_k(a, \, \rho)\, \ge\, m_K
 \quad(\rho \in  K, \ |a|\, \le \, \varepsilon_K, \ 0\, \le \, k\, < \, 2g).
\]
\end{lemma}
\begin{proof}
Let
$$\tau(z, \, y)\,  = \, (\overline z, \, \overline y) $$ 
be the real involution. For $x \in  I_k$, 
$x f_1(x)f_2(x)$ has sign $(-1)^k$. Thus $\tau$ fixes both points
of the fibre over $x$ when $k$ is even and interchanges them when
$k$ is odd. Therefore  
$$ \tau_*[\gamma_k]\,  = \, (-1)^k[\gamma_k]
 \qquad\text{in }H_1(\overline M_\rho;\, \ZZ).$$
For real $a$,  both differentials have real coefficients,  so
$$ \tau^*\overline{\alpha_\rho}\,  = \, \alpha_\rho, \qquad
 \tau^*\overline{\beta_{a, \, \rho}}\,  = \, \beta_{a, \, \rho}.$$
For any of these differentials $\omega$, 
$$\overline{ \int_{\gamma_k}\omega}
   \,  = \,  \int_{\tau_*\gamma_k}\omega
   \,  = \, (-1)^k \int_{\gamma_k}\omega.$$
Thus the periods are real for even $k$ and purely imaginary for odd $k$. When we divide by the phases in~\eqref{eq:closed_half_periods}, we get real numbers.

\medskip

Fix $\rho^0 \in \mathcal B_g$. For each $k$,  choose a closed contour in the $z$-plane that encloses only $r_k^0$ and $r_{k + 1}^0$,  with no other on the contour.  For $\rho$ near $\rho^0$, 
contours corresponding to these avoid all branch values,  and the lifts represent $[\gamma_k]$. Along the fixed contours, 
the branches of $y$ and the coefficients of the differentials
depend analytically on $\rho$. Also, 
\begin{equation}\label{eq:minus_polynomial_in_a}
 \beta_{a, \, \rho}
   \,  = \, \left(z-2a + \frac{a^2}{z}\right)
             \frac{f_2(z)}{y}\, dz, 
\end{equation}
so,  for fixed $\rho$,  each $B_k(a, \, \rho)$ is a polynomial in $a$
of degree at most two. When we integrate it along these contours, we see that they depend real analytically on $(a, \, \rho)$.

Finally,  suppose $K\, \ne\, \varnothing$. By
\eqref{eq:positive_interval_periods} and compactness,  the minimum
of all $A_k(\rho)$ and $B_k(0, \, \rho)$ over $\rho \in  K$ and
$0\, \le \, k\, < \, 2g$ is $m\, > \, 0$. Uniform continuity of the
finitely many $B_k$ on $[-1, \, 1]\times K$ gives
$0\, < \, \varepsilon_K\, \le \, 1$ such that
$|B_k(a, \, \rho)-B_k(0, \, \rho)|\, \le \, m/2$ for
$|a|\, \le \, \varepsilon_K$. Take $m_K\,  = \, m/2$.
\end{proof}

\bigskip

\subsection{The normalised period problem}\label{sub:normalised}

Define the open set
\[
 \mathcal D_g\,  = \, \{(a, \, \rho) \in \RR\times\mathcal B_g:
             B_k(a, \, \rho)\, > \, 0\text{ for }0\, \le \, k\, < \, 2g\}.
\]
For $(a, \, \rho) \in \mathcal D_g$,  put
\begin{equation}\label{eq:total_periods}
 A(\rho)\,  = \, \sum_{k=0}^{2g-1}A_k(\rho), \qquad
 B(a, \, \rho)\,  = \, \sum_{k=0}^{2g-1}B_k(a, \, \rho), 
\end{equation}
and normalise the differentials by
\begin{equation}\label{eq:normalizeddifferential}
 \omega^+ \,  = \, A^{-1}\alpha_\rho, \qquad
 \omega^-\,  = \, B^{-1}\beta_{a, \, \rho}.
\end{equation}

The horizontal coordinate forms are given by $(\omega^- - \omega^+  )/2$ and $i(\omega^-  +  \omega^+  )/2$.
The condition that these forms have vanishing real periods is that $\omega^+ $ and $\omega^-$ be \emph{period conjugate},  meaning
\begin{equation}\label{eq:period_conjugacy}
 \int_{\gamma_k}\omega^+  = \overline{ \int_{\gamma_k}\omega^-} \qquad (0 \le k < 2g).
\end{equation}

By~\eqref{eq:closed_half_periods}, 
\[
  \int_{\gamma_k}\omega^+ 
   \,  = \, \frac{2\sigma_kA_k}{A}, \qquad
 \overline{ \int_{\gamma_k}\omega^-}
   \,  = \, \frac{2\sigma_kB_k}{B}.
\]
Since $\sigma_k\, \neq\, 0$,  condition~\eqref{eq:period_conjugacy}
is equivalent to
\begin{equation}\label{eq:normalized_period_equations}
 \frac{A_k(\rho)}{A(\rho)}
   \,  = \, \frac{B_k(a, \, \rho)}{B(a, \, \rho)}
 \qquad (0\, \leq\, k\, < \, 2g).
\end{equation}
Since each side sums to one,  any $2g-1$ of these equations imply
the remaining equation,  matching the dimension of $\mathcal B_g$.

\medskip

Set
\[
 W_g\,  = \, \left\{u \in \RR^{2g}:
                  \sum_{k=0}^{2g-1}u_k\,  = \, 0\right\}.
\]
For $a \in \RR$,  let
$\mathcal D_{g, \, a}\,  = \, \{\rho \in \mathcal B_g:
(a, \, \rho) \in \mathcal D_g\}$. On this open set,  define
$\ell_k(a, \, \rho)\,  = \, \log(A_k(\rho)/B_k(a, \, \rho))$ and
\begin{equation}\label{eq:log_period_map}
 \begin{aligned}
 \mathcal F_{g, \, a} & :\mathcal D_{g, \, a} \longrightarrow  W_g, \\
 \mathcal F_{g, \, a}(\rho)
    & \,  = \, \bigl(\ell_k(a, \, \rho)-\ell_{av}(a, \, \rho)\bigr)_{k=0}^{2g-1}, 
  & \qquad
 \ell_{av} & \,  = \, \frac{1}{2g}\sum_{k=0}^{2g-1}\ell_k.
 \end{aligned}
\end{equation}
The source and target have dimension $2g-1$. By
\eqref{eq:positive_interval_periods}, 
$\mathcal D_{g, \, 0}\,  = \, \mathcal B_g$; write
$\mathcal F_g\,  = \, \mathcal F_{g, \, 0}$. Vanishing of this map means
that all ratios $A_k/B_k$ are equal; summing then gives
\begin{equation}\label{eq:zero_equivalence}
 \mathcal F_{g, \, a}(\rho)\,  = \, 0
 \quad\Longleftrightarrow\quad
 \eqref{eq:normalized_period_equations} \text{ holds}.
\end{equation}
In particular,  at $a\,  = \, 0$ the equations turn out to be 
\begin{equation}\label{eq:raw_zero_equations}
 C^2 A_k\,  = \, B_k, \qquad C^2\,  = \, B/A, \qquad
 C\, > \, 0, \qquad 0\, \leq\, k\, < \, 2g.
\end{equation}

\medskip

\begin{remark}\label{rem:one_ended_data}
Every zero $\rho$ of $\mathcal F_g$ determines Weierstrass data on a Riemann surface with only one puncture. Set
\[
 \kappa\,  = \, (AB)^{-1/2}, \qquad C\,  = \, \sqrt{B/A}.
\]
The Weierstrass data
\[
 G_0\,  = \, C\frac{f_1}{y}, \qquad
 \eta_0\,  = \, \kappa\, dz
\]
satisfy
\[
 G_0\eta_0\,  = \, A^{-1}\alpha_\rho, \qquad
 G_0^{-1}\eta_0\,  = \, B^{-1}\beta_{0, \, \rho}.
\]
Their horizontal real periods vanish by the normalised period
equations,  and $\eta_0$ is exact.

At the point $P_0$ over zero,  the orders of $G_0$ and $\eta_0$
are $-1$ and $1$,  respectively,  so the metric is regular.
At every nonzero branch point (not $\infty)$,  $\eta_0$ has order one
and $G_0$ has order $1$ or $-1$,  so the metric is regular.
All other finite points are regular.
At infinity the orders are $1$ and $-3$. Thus the horizontal
coordinate forms have largest pole order four,  and the end
has order three.
The poles of $G_0$ are $P_0$ and the points over
$r_2, \, r_4, \, \ldots, \, r_{2g}$,  all simple. Hence
$\deg G_0\,  = \, g + 1$ and the total curvature
is $-4\pi(g + 1)$. The deformation below introduces a second end at $P_0$.
\end{remark}

\section{Compactness of the one-ended zero set}
\label{sec:compactness}
Throughout this section $a\,  = \, 0$,  and $B_k\,  = \, B_k(0, \, \rho)$. Set
$$Z_g\,  = \, \{\rho \in \mathcal B_g:\ \mathcal F_g(\rho)\,  = \, 0\}, 
 \qquad \mathcal P\,  = \, \{0, \ 2, \, \ldots, \ 2g\}, 
 \qquad \mathcal Q\,  = \, \{1, \ 3, \, \ldots, \ 2g-1\}, $$
where $\mathcal P$ and $\mathcal Q$ index the poles and zeros of $h_\rho$. The positive
interval integrals in \eqref{eq:positive_interval_periods} sum to
$$A\,  = \,  \int_0^1\sqrt{|h_\rho(x)|}\, dx, 
 \qquad B\,  = \,  \int_0^1|h_\rho(x)|^{-1/2}\, dx.
$$
At a zero of the period map,  a common $C\, > \, 0$ satisfies
$C^2A_k\,  = \, B_k$ for all $0\, \le \,  k\, < \, 2g$,  with $C^2\,  = \, B/A$.
We exclude collisions of branch points along sequences in $Z_g$.

\subsection{Partial fractions and uniform integral bounds}

\begin{lemma}
\label{lem:partial_fractions}
For every $\rho \in \mathcal B_g$,  there exist positive numbers
$\mu_j$,  $j \in  \mathcal P$,  and $\nu_j$,  $j \in  \mathcal Q$,  such that
\begin{align}
 h_\rho(z)  & \,  = \, \sum_{j \in  \mathcal P}\frac{\mu_j}{z-r_j}, 
  & \sum_{j \in  \mathcal P}\mu_j & \,  = \, 1, 
 \label{eq:h_partial_fractions}\\
 \frac1{h_\rho(z)}
    & \,  = \, z-m_1-\sum_{j \in  \mathcal Q}\frac{\nu_j}{z-r_j}, 
  & \sum_{j \in  \mathcal Q}\nu_j & \,  = \, m_2-m_1^2\, \le \, \frac{1}{4}, 
 \label{eq:inverse_partial_fractions}
\end{align}
where $m_\ell\,  = \, \sum_{j \in  \mathcal P}\mu_jr_j^\ell$ for $\ell\,  = \, 1, \, 2$.
In particular,  $h_\rho'(x)\, < \, 0$ at every point that is not a pole.
\end{lemma}
\begin{proof}
The zeros and poles of $h_\rho\,  = \, f_1/F_2$ strictly alternate on the
real axis,  with a pole at each end of the ordered list. Hence its
residues $\mu_j$ are positive. Since
$h_\rho(z)\,  = \, z^{-1} + O(z^{-2})$,  its partial fractions have no
polynomial part and $\sum\mu_j\,  = \, 1$. Hence
\[
 h_\rho'(x)\,  = \, -\sum_{j \in  \mathcal P}\frac{\mu_j}{(x-r_j)^2}\, < \, 0, 
\]
so the residues of $1/h_\rho$ at its poles $r_j$,  $j \in  \mathcal Q$,  are
$1/h_\rho'(r_j)\,  = \, -\nu_j\, < \, 0$. Expanding at infinity gives
\[
 \begin{aligned}
 h_\rho(z) & \,  = \, z^{-1} + m_1z^{-2} + m_2z^{-3} + O(z^{-4}), \\
 h_\rho(z)^{-1} & \,  = \, z-m_1 + (m_1^2-m_2)z^{-1} + O(z^{-2}), 
 \end{aligned}
\]
which proves \eqref{eq:inverse_partial_fractions}. Finally, 
$0\, \le \,  r_j\, \le \, 1$ and $\sum\mu_j\,  = \, 1$ imply
$m_2-m_1^2\, \le \,  m_1(1-m_1)\, \le \, 1/4$.
\end{proof}

\begin{lemma}
\label{lem:integral_bounds}
Set $K_A\,  = \, 2\sqrt{2(g + 1)}$ and $K_B\,  = \, 1 + \sqrt{2g}$. Uniformly
on $\mathcal B_g$, 
\begin{equation}\label{eq:total_bounds}
 A\, \le \,  K_A, 
 \qquad B\, \le \,  K_B, 
 \qquad AB\, \ge\, 1.
\end{equation}
Consequently,  $A\, \ge\,  K_B^{-1}$ and $B\, \ge\,  K_A^{-1}$.
At every zero of $\mathcal F_g$, 
$K_A^{-1}\, \le \,  C\, \le \,  K_B$.

For every measurable subset $E \subset [0, \, 1]$ of Lebesgue measure
$\epsilon$, 
\begin{equation}\label{eq:uniform_integrability}
\begin{split}
  \int_E \sqrt{|h_\rho(x)|}\, dx
       & \, \le \, 4\sqrt{g + 1}\, \sqrt{\epsilon}, \\
  \int_E\frac{dx}{\sqrt{|h_\rho(x)|}}
       & \, \le \, \epsilon + 2\sqrt{g}\, \sqrt{\epsilon}.
\end{split}
\end{equation}
\end{lemma}
\begin{proof}
Using $\sqrt{|\sum t_j|}\, \le \, \sum\sqrt{|t_j|}$ and
$\int_0^1|x-r|^{-1/2}\, dx\, \le \, 2\sqrt2$ for $r \in [0, \, 1]$, we have:
\[
 \begin{aligned}
 A & \, \le \, 2\sqrt2\sum_{j \in  \mathcal P}\sqrt{\mu_j}\, \le \,  K_A, \\
 B & \, \le \, 1 + 2\sqrt2\sum_{j \in  \mathcal Q}\sqrt{\nu_j}\, \le \,  K_B.
 \end{aligned}
\]
Here $|x-m_1|\, \le \, 1$ on $[0, \, 1]$. Using  Cauchy--Schwarz, we have  $AB\, \ge\, 1$, and hence this proves all the required bounds,  including $K_A^{-2}\, \le \,  C^2\,  = \, B/A\, \le \,  K_B^2$ at a zero.

If $\epsilon_-$ and $\epsilon_ + $ are the measures of the subsets 
of $E$ on either side of $r$,  monotonicity of $t^{-1/2}$ gives
$$\int_E|x-r|^{-1/2}\, dx
 \, \le \, 2\sqrt{\epsilon_-} + 2\sqrt{\epsilon_ + }\, \le \, 4\sqrt{\epsilon}.$$

Further, the inequalities $\sum\sqrt{\mu_j}\, \le \, \sqrt{g + 1}$ and
$\sum\sqrt{\nu_j}\, \le \, \sqrt g/2$,  prove
\eqref{eq:uniform_integrability}.
\end{proof}

The following identity is for the clusters containing equally many zeros and poles.
\begin{lemma}
\label{lem:balanced_identity}
Let $n\, \ge\, 1$,  and let
$$q(z)\,  = \, \frac{\prod_{\ell=1}^n(z-u_\ell)}
                  {\prod_{\ell=1}^n(z-v_\ell)}$$
have $2n$ distinct real zeros and poles that strictly alternate.
Put $d\,  = \, \sum_{\ell=1}^nv_\ell-\sum_{\ell=1}^nu_\ell$ and
$M\,  = \, |d|$. Then $M\, > \, 0$,  and
\begin{equation}\label{eq:balanced_identity}
  \int_{\{q\, < \, 0\}}\sqrt{|q(x)|}\, dx
 \,  = \,  \int_{\{q\, < \, 0\}}\frac{dx}{\sqrt{|q(x)|}}
 \,  = \, \frac{\pi M}{2}.
\end{equation}
\end{lemma}
\begin{proof}
Put zeros and poles in an increasing order. Since they strictly alternate, 
the differences $v_\ell - u_\ell$ and the residues of $q$ all have the same sign. 
Thus $d\, \ne \, 0$ and
$$q(z)\,  = \, 1 + \operatorname{sign}(d)
             \sum_{\ell=1}^n\frac{c_\ell}{z-v_\ell}, 
 \qquad c_\ell\, > \, 0, \qquad\sum_{\ell=1}^nc_\ell\,  = \, M.$$
Hence $\mathrm{Im}(q)$ has sign $-\operatorname{sign}(d)$ in the upper
half-plane. Since $q$ has no zero or pole there,  it has an analytic square root tending to one at infinity. The imaginary parts of the boundary values of $\sqrt q$ and $q^{-1/2}$ on $\{q\, < \, 0\}$ are
$-\operatorname{sign}(d)\sqrt{|q|}$ and
$\operatorname{sign}(d)|q|^{-1/2}$. 

For large $z$,  we have $$\sqrt{q} - 1\,  = \, \frac{d}{2z} + O(z^{-2}),
 \qquad q^{-1/2} - 1\,  = \, -\frac{d}{2z} + O(z^{-2}).$$
We apply Cauchy's theorem to each function in an upper half-disc of
radius $R$. We go from $-R$ to $R$ along the real axis and return along the upper semicircle,  taking a small semicircle around each zero and
pole. Since the singularities have order at most $1/2$, a small arc of radius $\epsilon$ gives $O(\sqrt{\epsilon})$. 

Therefore these vanish as $\epsilon \to 0$. On the large arc,  the above expansions give $i\pi d/2$ and $-i\pi d/2$ as $R \to \infty$. Now, using  Cauchy's theorem, we have 
$$\operatorname{sign}(d)\int_{\{q\, < \, 0\}}\sqrt{|q(x)|}\, dx
 \,  = \, \frac{\pi d}{2}, \qquad
 \operatorname{sign}(d)\int_{\{q\, < \, 0\}}\frac{dx}{\sqrt{|q(x)|}}
 \,  = \, \frac{\pi d}{2}.$$
Since $\operatorname{sign}(d)d\, = \, M$,  we get \eqref{eq:balanced_identity}.
\end{proof}

\subsection{Limiting branch points}

\begin{theorem}
\label{thm:compact_zeros}
The set $Z_g$ is compact in $\mathcal B_g$.
\end{theorem}
\begin{proof}
If $Z_g = \varnothing$, the result is trivial. 
Otherwise, let $(\rho^{(n)})_{n\in\mathbb{N}}$ be a sequence in $Z_g$.
Passing to a subsequence if required, we write
$$r_j^{(n)} \longrightarrow \lambda_j, 
 \qquad 0 \, = \, \lambda_0\, \le \, \cdots\, \le \, \lambda_{2g}\,  = \, 1.$$
Set $C_n\, = \, \sqrt{B(\rho^{(n)})/A(\rho^{(n)})}$. The period
equations and Lemma~\ref{lem:integral_bounds} give
$$ C_n^2A_k(\rho^{(n)})\, = \, B_k(\rho^{(n)}), 
 \qquad K_A^{-1}\, \le \,  C_n\, \le \,  K_B.$$
After a further subsequence,  $C_n  \to  C_0 \in [K_A^{-1}, \, K_B]$.
Write
$$h_n\,  = \, h_{\rho^{(n)}}, \qquad
 p_n\,  = \, \sqrt{|h_n|}, \qquad q_n\,  = \, |h_n|^{-1/2}.$$
Thus the period equations turn out to be
$$\int_{r_k^{(n)}}^{r_{k + 1}^{(n)}}
       (C_np_n-C_n^{-1}q_n)\, dx\,  = \, 0
 \qquad(0\, \le \,  k\, < \, 2g).$$

\medskip\noindent
\emph{1. Clusters.}
A cluster is a maximal set  containing consecutive numbers 
$\mathcal I\,  = \, \{s, \, \ldots, \ t\}$ with $\lambda_s\,  = \, \cdots\,  = \, \lambda_t$.
To prove the theorem, it is enough to prove that every cluster is a singleton. If every cluster is a singleton, then the limit lies in $\mathcal B_g$,  and since
$\mathcal F_g$ is continuous, it will imply that it lies in $Z_g$.

\medskip\noindent
\emph{2. Factoring at a cluster.}

For a nonsingleton cluster $\mathcal I\,  = \, \{s, \, \ldots, \ t\}$,  set
$$b_n\,  = \, r_s^{(n)}, \qquad
 \delta_n\,  = \, r_t^{(n)}-r_s^{(n)}\, > \, 0, 
 \qquad \delta_n \longrightarrow 0.$$
Factor
$$h_n(z)\,  = \, H_n(z)Q_n(z), \qquad
 Q_n(z)\,  = \, 
 \frac{\displaystyle\prod_{j \in  \mathcal Q\cap \mathcal I}(z-r_j^{(n)})}
      {\displaystyle\prod_{j \in  \mathcal P\cap \mathcal I}(z-r_j^{(n)})}.$$
By maximality of $\mathcal I$,  there is $d\, > \, 0$ such that,  for all sufficiently
large $n$,  every zero and pole of $H_n$ has distance at least $d$ from
$[b_n, \, b_n + \delta_n]$.
Hence
$$\left|\frac{d}{dx} \log|H_n(x)| \right| \, \le \, \frac{2g + 1}{d}, \qquad
 0\, < \, c\, \le \,  a_n\, : = \, |H_n(b_n)|\, \le \,  K.$$
Integrating this equation, we get 
\begin{equation}\label{eq:relative_outside_factor}
 |H_n(x)|\,  = \, a_n\bigl(1 + O(\delta_n)\bigr), 
 \qquad b_n\, \le \,  x \, \le \,  b_n + \delta_n, 
\end{equation}
and similarly:
$|H_n(x)|^{\pm1/2}\,  = \, a_n^{\pm1/2}(1 + O(\delta_n))$.

\medskip\noindent
\emph{3. Excluding odd nonsingleton clusters.}

Suppose $|\mathcal I|\,  = \, 2m + 1\, \ge \, 3$ and put
$\varepsilon\,  = \, |\mathcal P\cap \mathcal I|-|\mathcal Q\cap \mathcal I| \in \{1, \ -1\}$.
Rescaling gives
\[
 Q_n(b_n + \delta_n u)\,  = \, \delta_n^{-\varepsilon}
                         \widetilde h_n(u), \qquad 0\, \le \,  u\, \le \, 1.
\]
Either $\widetilde h_n$ (if $\varepsilon\,  = \, 1$) or its
reciprocal (if $\varepsilon\,  = \, -1$) is a rational function with monic
numerator and denominator and strictly alternating zeros and poles,  with $m + 1$
poles,  $m$ zeros,  and poles at $0$ and $1$.
Lemma~\ref{lem:integral_bounds} therefore bounds both
\[
  \int_0^1\sqrt{|\widetilde h_n|}\, du, 
 \qquad  \int_0^1|\widetilde h_n|^{-1/2}\, du
\]
above and below by positive constants depending only on $m$. Set
\begin{equation}\label{eq:AIN_BIN}
 \begin{aligned}
 A_{\mathcal I, \, n} & \,  = \, \sum_{k=s}^{t-1}A_k(\rho^{(n)})
        \,  = \,  \int_{b_n}^{b_n + \delta_n}p_n\, dx, \\
 B_{\mathcal I, \, n} & \,  = \, \sum_{k=s}^{t-1}B_k(\rho^{(n)})
        \,  = \,  \int_{b_n}^{b_n + \delta_n}q_n\, dx.
 \end{aligned}
\end{equation}
The rescaling and \eqref{eq:relative_outside_factor} give $c, \, K\, > \, 0$ such that
$$\begin{aligned}
 c\delta_n^{1 - \varepsilon/2}\, \le \,  A_{\mathcal I, \, n}
        & \, \le \,  K\delta_n^{1 - \varepsilon/2}, \\
 c\delta_n^{1 + \varepsilon/2}\, \le \,  B_{\mathcal I, \, n}
        & \, \le \,  K\delta_n^{1 + \varepsilon/2}.
 \end{aligned}$$
Adding the period equations for $s\, \le\, k\, < \, t$, we get
$C_n^2\,  = \, B_{\mathcal I, \, n}/A_{\mathcal I, \, n}$,  which tends to $0$ for
$\varepsilon\,  = \, 1$ and to $ \infty$ for $\varepsilon\,  = \, -1$.
Both contradict $C_n \to  C_0 \in (0, \,  \infty)$.  

\medskip\noindent
\emph{4. The limiting function and period equations.}
Let $$\mathcal P_*\,  = \, \{j \in  \mathcal P : \{j\}\text{ is a cluster}\}, \qquad
 \mathcal Q_*\,  = \, \{j \in  \mathcal Q:\{ j \}\text{ is a cluster}\}, $$
\begin{equation}\label{eq:limitingh_0}
 h_0(z)\,  = \, \frac{\displaystyle\prod_{j \in  \mathcal Q_*}(z-\lambda_j)}{\displaystyle\prod_{j \in  \mathcal P_*}(z-\lambda_j)}, 
\end{equation}
where, when we have no indices in the product, we take it equal to $1$. The functions $h_n$,  $p_n$,  and
$q_n$ converge respectively to $h_0$, 
$p_0\,  = \, \sqrt{|h_0|}$,  and $q_0\,  = \, |h_0|^{-1/2}$,  uniformly on compact
sets avoiding the limiting cluster positions. Moreover,  $p_n \to  p_0$
and $q_n \to  q_0$ in $L^1([0, \, 1])$. Indeed, 
\eqref{eq:uniform_integrability} gives $\omega(\epsilon) \to 0$
such that $\sup_n \int_E(p_n + q_n)\, dx\, \le \, \omega(\epsilon)$
whenever $|E|\, \le \, \epsilon$. Choose a relatively open set
$E_\epsilon \subset [0, \, 1]$ containing all the $\lambda_j$,  with
$|E_\epsilon|\, \le \, \epsilon$. Fatou's lemma gives the same bound for $p_0 + q_0$ on
$E_\epsilon$,  while convergence is uniform on its complement. Hence
\[
 \limsup_{n \to  \infty}
 \bigl(\|p_n-p_0\|_{L^1([0, \, 1])}
        + \|q_n-q_0\|_{L^1([0, \, 1])}\bigr)
 \, \le \, 2\omega(\epsilon), 
\]
which proves the claim. Since $C_n  \to  C_0$ and $C_0 > \, 0$, 
$$F_n\,  = \, C_n p_n - C_n^{-1}q_n \longrightarrow 
 F_0\,  = \, C_0 p_0 - C_0^{-1}q_0
 \quad\text{in }L^1([0, \, 1]).$$
For $\lambda_k\, < \, \lambda_{k + 1}$,  let
$J_n\,  = \, (r_k^{(n)}, \, r_{k + 1}^{(n)})$ and
$J\,  = \, (\lambda_k, \, \lambda_{k + 1})$. Then
$|J_n\mathbin{\triangle}J| \to 0$,  and
$$\left| \int_{J_n}F_n\, dx - \int_JF_0\, dx\right|
 \, \le \, \|F_n - F_0\|_{L^1([0, \, 1])}
     +  \int_{J_n\mathbin{\triangle}J}|F_0|\, dx \longrightarrow 0.$$
Now the period equation  gives us
\begin{equation}\label{eq:limiting_gap_period}
  \int_{\lambda_k}^{\lambda_{k + 1}}
 \bigl(C_0 p_0 - C_0^{-1} q_0\bigr)\, dx\,  = \, 0
 \qquad\text{whenever }\lambda_k\, < \, \lambda_{k + 1}.
\end{equation}

\medskip\noindent
\emph{5. The constraint from an even cluster.}

Let $\mathcal I\,  = \, \{s, \, \ldots, \ s + 2m-1\}$,  $m\, \ge\, 1$,  be the cluster of even size, 
with the notation of Step~2. Since $Q_n$ is positive outside
$[b_n, \, b_n + \delta_n]$ and changes sign at each zero and pole, 
$$D_n\,  = \, \{x \in \mathbb R:Q_n(x)\, < \, 0\}
 \,  = \, \bigcup_{\ell=0}^{m-1}
   (r_{s + 2\ell}^{(n)}, \, r_{s + 2\ell + 1}^{(n)}).$$
The alternating order of the zeros and poles gives
$$ M_n\,  = \, \left|\sum_{j \in  \mathcal P\cap \mathcal I}r_j^{(n)}
             -\sum_{j \in  \mathcal Q\cap \mathcal I}r_j^{(n)}\right|
 \,  = \, \sum_{\ell=0}^{m-1}
   (r_{s + 2\ell + 1}^{(n)}-r_{s + 2\ell}^{(n)})\, > \, 0.$$
Lemma~\ref{lem:balanced_identity} and
\eqref{eq:relative_outside_factor} give
$$\int_{D_n}|Q_n|^{1/2}\, dx
 \,  = \,  \int_{D_n}|Q_n|^{-1/2}\, dx\,  = \, \frac{\pi M_n}{2}, $$
$$ \begin{aligned}
 A_{D, \, n}\, : = \,  \int_{D_n}p_n\, dx
    & \,  = \, a_n^{1/2}\frac{\pi M_n}{2}(1 + O(\delta_n)), \\
 B_{D, \, n}\, : = \,  \int_{D_n}q_n\, dx
    & \,  = \, a_n^{-1/2}\frac{\pi M_n}{2}(1 + O(\delta_n)).
 \end{aligned}
$$
Now we add the period equation over all components of $D_n$
and cancel $M_n\, > \, 0$,  we get
$$ C_n^2A_{D, \, n}\,  = \, B_{D, \, n}, \qquad
 C_n^2a_n\, = \, \frac{1 + O(\delta_n)}{1 + O(\delta_n)} \longrightarrow 1.$$
The factors from the other clusters (of even size) tend to $1$,  so
$H_n(b_n)  \to  h_0(\lambda_s)$.
There is no cluster having only one element that has limiting position $\lambda_s$,  hence this
value is finite and nonzero. Thus
\begin{equation}\label{eq:unit_level_node}
 C_0^2|h_0(\lambda_s)|\,  = \, 1.
\end{equation}

\medskip\noindent
\emph{6. Excluding clusters of even size.}
After removing the clusters of even size,  the remaining zeros and poles still
strictly alternate,  with a pole at each end of the ordered list,  and
$|\mathcal P_*|\,  = \, |\mathcal Q_*| + 1$.
The residue argument of Lemma~\ref{lem:partial_fractions} therefore gives
\[
 h_0(z)\,  = \, \sum_{j \in  \mathcal P_*}\frac{\gamma_j}{z-\lambda_j}, 
 \qquad \gamma_j\, > \, 0, \qquad
 h_0'(x)\,  = \, -\sum_{j \in  \mathcal P_*}\frac{\gamma_j}{(x-\lambda_j)^2}\, < \, 0
\]
away from its poles. At least one pole remains.
Suppose an even cluster has limiting position $\lambda_s$.
Since $\lambda_0\,  = \, 0\, < \, 1\,  = \, \lambda_{2g}$,  choose $k$ with
$\lambda_k\, < \, \lambda_{k + 1}$ and
$\lambda_s \in \{\lambda_k, \, \lambda_{k + 1}\}$,  and put
$J\,  = \, (\lambda_k, \, \lambda_{k + 1})$. On $J$,  $h_0$ has constant sign,  so $|h_0|$ is strictly monotone. It is continuous and nonzero at $\lambda_s$,  where \eqref{eq:unit_level_node} gives
$C_0^2|h_0(\lambda_s)|\,  = \, 1$. Hence
\begin{equation}\label{eq:limiting_period_integrand}
 F_0(x)\,  = \, C_0\sqrt{|h_0(x)|}
          -\frac{1}{C_0\sqrt{|h_0(x)|}}
       \,  = \, \frac{C_0^2|h_0(x)|-1}{C_0\sqrt{|h_0(x)|}}
\end{equation}
has a constant sign on $J$. Its integrability implies
$ \int_J F_0\, dx\, \ne\, 0$.  This contradicts \eqref{eq:limiting_gap_period}.
Thus no even cluster exists.

All clusters are therefore singletons.  This proves the theorem. 
\end{proof}

\begin{remark}
We note that the compactness of $Z_g$ does not a priori guarantee its non-emptiness. 
The fact that $Z_g$ is non-empty, and thus that the period problem for 
$a=0$ possesses at least one solution, is established in Theorem~\ref{thm:full_degree} by computing the Brouwer degree of $\mathcal{F}_g$.
\end{remark}

\section{Symmetry and the degree of the full period map}
\label{sec:symmetric_degree}
We continue to assume that $a=0$ throughout this section. We first compute the degree on the fixed locus of the reflection,
using gap estimates inspired by Sato's construction~\cite{sato1996tohoku}.
We then use the reflection to show that the degree on the full
chamber is the same.
All degrees in this section are taken modulo two.

\subsection{Reflection and gap coordinates}
Define the reflection $\mathcal{R}:\mathcal{B}_g\to\mathcal{B}_g$ by 
$$
\mathcal R\rho = (1-r_{2g-1}, \ldots, 1-r_1),
$$
and let $\mathcal{S}:W_g\to W_g$ be the coordinate reversal given by 
$$
\mathcal{S}(u_0,\dots,u_{2g-1})=(u_{2g-1},\dots,u_0).
$$

Since $h_{\mathcal R\rho}(z) = -h_\rho(1-z)$,  reflection reverses
the order of the interval periods. 
Hence we have the equivariance relation
\begin{equation}\label{eq:reflection_equivariance}
 \mathcal F_g\circ\mathcal R = \mathcal S\circ\mathcal F_g.
\end{equation}
Both fixed sets $\mathcal B_g^{\mathcal R}$ and
$W_g^{\mathcal S}$ have dimension $g-1$. We describe the first
of these sets by gap coordinates $x \in (0,  \infty)^{g-1}$.
These give a diffeomorphism
$\Gamma:(0,  \infty)^{g-1} \to \mathcal B_g^{\mathcal R}$,  defined by
\begin{equation}\label{eq:symmetric_gaps}
 \begin{gathered}
 a_0 = 0, \qquad a_i = 1 + \sum_{k = 1}^{i-1}x_k\quad(1 \le i \le g), 
 \qquad \delta = \frac{1}{2a_g}, \\
 r_g = \frac{1}{2}, \qquad
 r_{g\pm i} = \frac{1}{2}\pm\delta a_i\quad(1 \le i \le g).
 \end{gathered}
\end{equation}
For $g = 1$,  the fixed locus is the point $r_1 = 1/2$.

For $m \ge 1$,  put
$$
 \mathcal A_m: = \{(a_1, \ldots, a_m) \in \RR^m:
 a_1 = 1, \ a_j < a_{j + 1}\ (1 \le j < m)\}, 
 \qquad \mathcal A_1 = \{(1)\}, 
$$
and put $a_0 = 0$ throughout. A quantity with index $m$ depends
on the tuple $(a_1, \ldots, a_m)$. We usually leave this
dependence out of the notation.
For $(a_1, \ldots, a_N) \in \mathcal A_N$,  define
\begin{equation}\label{eq:sato_rational}
 \Psi_N(z) = z\prod_{j = 1}^N(z^2-a_j^2)^{(-1)^j}, 
 \qquad \Psi_0(z) = z.
\end{equation}
Let $I_i = [a_{i-1}, a_i]$ for $1 \le i \le N$,  and set
\begin{equation}\label{eq:symmetric_ratios}
 f_{N, i}: =
 \frac{ \int_{I_i}|\Psi_N(t)|^{-1/2}\, dt}
      { \int_{I_i}|\Psi_N(t)|^{1/2}\, dt}, 
 \qquad
 \phi_{N, i}: = f_{N, i + 1}-f_{N, i}\quad(1 \le i < N).
\end{equation}
Both integrals are finite and positive. The ratios are continuous.

\begin{lemma}\label{lem:symmetric_period_reduction}
Let $\rho = \Gamma(x)$ and 
$\ell_k = \log(A_k(\rho)/B_k(0, \rho))$. Then
\begin{equation}\label{eq:symmetric_log_identification}
 \ell_{g + i -1} = -\log\delta + (-1)^g\log f_{g, i}
 \qquad(1 \le i \le g).
\end{equation}
Also,  $\mathcal{F}_g(\rho) = 0$ if and only if
$\phi_{g, i} = 0$ for every $1 \le i < g$.
\end{lemma}
\begin{proof}
Using $z = \frac{1}{2} + \delta t$,  the interval
$[r_{g + i-1}, r_{g + i}]$ becomes $I_i$. We have
$$
 h_\rho\!\left(\frac{1}{2} + \delta t\right)
  = \delta^{-1}\Psi_g(t)^{(-1)^{g + 1}}.
$$
Using \eqref{eq:positive_interval_periods},  we get
$$
 \frac{A_{g + i-1}(\rho)}{B_{g + i-1}(0, \rho)}
  = \delta^{-1}f_{g, i}^{(-1)^g}, 
$$
which proves \eqref{eq:symmetric_log_identification}.
Reflection pairs the other intervals,  so
$\ell_{g-i} = \ell_{g + i-1}$. By \eqref{eq:log_period_map},
$\mathcal F_g$ vanishes exactly when
$f_{g, 1}, \ldots, f_{g, g}$ are all equal.
\end{proof}

\subsection{Order comparisons}

Fix $a_1, \ldots, a_{N-1}$. We write $\phi_{N, i}(a)$ and
$\Psi_N(\, \cdot\, ;a)$ when $a_N = a > a_{N-1}$.

\begin{lemma}\label{lem:order_comparisons}
Let $N \ge 3$,  $1 \le i \le N-2$,  and $s = (-1)^N$. Then
\begin{equation}\label{eq:addition_comparison}
 s\phi_{N-1, i} \ge 0\quad\Longrightarrow\quad s\phi_{N, i} > 0.
\end{equation}
If $a' > a > a_{N-1}$,  then
\begin{equation}\label{eq:movement_comparison}
 s\phi_{N, i}(a) \le 0\quad\Longrightarrow\quad s\phi_{N, i}(a') < 0.
\end{equation}
\end{lemma}
\begin{proof}
Let $w$ be positive,  with $w, w^{-1}$ integrable,  and put
$Q_I(w) = \int_Iw^{-1}/ \int_Iw$. Suppose $H$ is positive,
continuous,  and strictly increasing on $I_i\cup I_{i + 1}$.
Putting $c = H(a_i)$,  we get
$$
 Q_{I_i}(w/\sqrt H) < cQ_{I_i}(w), \qquad
 Q_{I_{i + 1}}(w/\sqrt H) > cQ_{I_{i + 1}}(w).
$$
Both inequalities reverse when $H$ is decreasing.
For \eqref{eq:addition_comparison},  take
$w = |\Psi_{N-1}|^{1/2}$ and $H(t) = (a_N^2-t^2)^{-s}$.
For \eqref{eq:movement_comparison},  take
$w = |\Psi_N(\, \cdot\, ;a)|^{1/2}$ and
$$
 H(t) = \left(\frac{a'^2-t^2}{a^2-t^2}\right)^{-s}.
$$
In both cases, $w/\sqrt H$ is the weight after the change.  Now we subtract the two inequalities. This proves the lemma.
\end{proof}

\subsection{Boundary limits}

Fix $N \ge 2$. Put $s = (-1)^N$ and $b = a_{N-1}$,  and define
$$\begin{gathered}
 T_{N-2}(b): =\frac{\displaystyle \int_{a_{N-2}}^b\Psi_{N-2}(t)^{-1/2}\, dt} {\displaystyle \int_{a_{N-2}}^b\Psi_{N-2}(t)^{1/2}\, dt}, \\
 J_q: = \int_0^1\left(\frac{1-u^2}{u}\right)^{sq}\, du
 \quad\left(q = \pm\frac{1}{2}\right).
 \end{gathered}
$$
Here $\Psi_{N-2} > 0$ on $(a_{N-2}, b]$. All the integrals are
finite and positive. For $N = 2$,  we use $a_0 = 0$,  $\Psi_0(t) = t$, and $b = 1$.

When $a_N = b+\delta$ with $\delta \to 0$,  or
$a_N = R \to  \infty$,  we allow the remaining tuple to vary on compact
subsets of $\mathcal A_{N-1}$. The below limits will be uniform limits on these compact sets. For $b \to  \infty$,  with
$N \ge 3$,  we use compact subsets of
$\mathcal A_{N-2}$. We write $U \sim V$ when
$U/V \to 1$.

\begin{lemma}\label{lem:symmetric_boundary_limits}
With this notation,  as $a_N\downarrow b$,
\begin{align}
 f_{N, i} &  \longrightarrow  f_{N-2, i}
  &  & (1 \le i \le N-2), \label{eq:earlier_pair_cancellation}\\
 f_{N, N-1} &  \longrightarrow  T_{N-2}(b), 
 \label{eq:outer_pair_cancellation}\\
 f_{N, N} &  \longrightarrow \Psi_{N-2}(b)^{-1}.
 \label{eq:last_pair_cancellation}
\end{align}
As $R = a_N \to  \infty$, 
\begin{equation}\label{eq:large_last_root}
 f_{N, N-1}\sim f_{N-1, N-1}R^{-2s}, \qquad
 f_{N, N}\sim\frac{J_{-1/2}}{J_{1/2}}R^{-s}.
\end{equation}
For $N \ge 3$,  as $b \to  \infty$, 
\begin{equation}\label{eq:penultimate_root_limit}
 T_{N-2}(b)\sim\frac{2 + s}{2-s}\, b^{-s}.
\end{equation}
\end{lemma}
\begin{proof}
Fix a compact $K \subset \mathcal A_{N-1}$ and let
$q = \pm\frac{1}{2}$. Since the set is compact,  the fixed endpoints
stay a positive distance apart. Thus the integrals at the square-root
singularities are uniformly bounded on bounded intervals. All
estimates below are uniform on $K$,  unless another compact set
is stated.

Let $a_N = b + \delta$. Then
\begin{equation}\label{eq:colliding_pair_factorization}
 \Psi_N = \Psi_{N-2}C_\delta^s, \qquad
 C_\delta(z) = \frac{z^2-(b + \delta)^2}{z^2-b^2}.
\end{equation}
The estimate $C_\delta^{sq} = 1 + O_K(\delta)$ holds on all the earlier
intervals and proves \eqref{eq:earlier_pair_cancellation}. For the integral on
$[a_{N-2}, b]$,  take $b-\eta$,  with $\eta > 0$ chosen independently
of the tuple in $K$,  and integrate separately on the two intervals.
Away from $b$ the error is $O_K(\delta)$,  and near $b$ we have
$$
 |C_\delta(t)^{sq}-1|
 \le C_K\sqrt{\frac{\delta}{b-t}}.
$$
Since $\Psi_{N-2}^q$ is bounded near $b$,  integrating gives
$$\int_{a_{N-2}}^b|\Psi_N(t)|^q\, dt
 = \int_{a_{N-2}}^b\Psi_{N-2}(t)^q\, dt + O_K(\sqrt\delta).$$
We calculate the integral between the last two parameters by putting
$t = b + \delta u$. Since
$ \int_0^1((1-u)/u)^{sq}\, du = \pi/2$,  this gives
$$
 \delta^{-1} \int_b^{b + \delta}|\Psi_N(t)|^q\, dt
  = \frac\pi2\Psi_{N-2}(b)^q\bigl(1 + O_K(\delta)\bigr).
$$
Now take the ratios. The limiting denominators have a positive lower bound
on $K$,  so we obtain the other two collision limits.

Let $R = a_N \to  \infty$ and take $M$ larger than all the earlier
parameters for tuples in $K$. For $0 < t < 2M$,  almost everywhere and
uniformly on $K$,  we have
$$|\Psi_N(t)|^q
 = R^{2sq}|\Psi_{N-1}(t)|^q\bigl(1 + O_K(R^{-2})\bigr),
$$
and integrating for each exponent and then dividing gives the first relation in
\eqref{eq:large_last_root}.
Now take $R \ge 4M$. For $2M/R \le u < 1$,  write
$$P_R(u): = R^{-s}|\Psi_N(Ru)| = \left(\frac{1-u^2}{u}\right)^s \prod_{j = 1}^{N-1}\left(1-\frac{a_j^2}{R^2u^2}\right)^{(-1)^j}. $$

The factors $1 - a_j^2/(R^2u^2)$ lie in $[3/4, 1]$,  and tend
to one uniformly on $K$ for fixed $u > 0$. Also,
$P_R(u)^q \le C_K[u(1 - u)]^{-1/2}$.
We set the integrand equal to zero below $2M/R$.  Dominated convergence gives
$$\int_{2M/R}^1P_R(u)^q\, du = J_q + o_K(1). $$
For the integral on the fixed interval,  from the earlier expansion,  we have 
$$ R^{-(1 + sq)} \int_b^{2M}|\Psi_N(t)|^q\, dt
 = O_K(R^{sq-1}) = o_K(1). $$
We add these integrals to obtain $ \int_b^R|\Psi_N(t)|^q\, dt
= R^{1 + sq}(J_q + o_K(1))$. Taking the ratio of these proves the second relation.

For the last limit,  suppose $N \ge 3$ and let
$L \subset \mathcal A_{N-2}$ be compact. Choose
$M_0 > 2a_{N-2}$ for all tuples in $L$. For $t \ge M_0$,
$$ \Psi_{N-2}(t)^q = t^{sq} + O_L(t^{sq-2}).$$ The integrals over
$[a_{N-2}, M_0]$ are uniformly bounded. Integrating the expansion,  we get
$$\int_{a_{N-2}}^b\Psi_{N-2}(t)^q\, dt
  = \frac{b^{1 + sq}}{1 + sq} + O_L(1).
$$
Therefore the  ratio gives \eqref{eq:penultimate_root_limit}.
\end{proof}

\subsection{Uniform gap signs}

\begin{lemma}\label{lem:uniform_gap_signs}
Fix $N \ge 2$,  $1 \le i < N$,  and a nonempty compact set
$K \subset \mathcal A_i$. Then there exist $0 < \epsilon_i < R_i$,
depending only on $N, i, K$,  such that every
$(a_1, \ldots, a_N) \in \mathcal A_N$ with
$(a_1, \ldots, a_i) \in  K$ satisfies
\begin{equation}\label{eq:uniform_gap_signs}
 \begin{aligned}
 \operatorname{sign}\phi_{N, i} & = (-1)^i
  &  & \text{if }0 < a_{i + 1}-a_i \le \epsilon_i, \\
 \operatorname{sign}\phi_{N, i} & = (-1)^{i + 1}
  &  & \text{if }a_{i + 1}-a_i \ge R_i.
 \end{aligned}
\end{equation}
\end{lemma}
\begin{proof}
Fix $i, K$. We use strong induction on $N \ge i + 1$,  and put
$s = (-1)^N$. Since $f_{i, i}$ is continuous and positive,
it is bounded above and away from zero on $K$.

For $N = i + 1$,  put $b = a_i$. Using the collision limits,  we get
\begin{equation}\label{eq:last_gap_collision_sign_limit}
 \lim_{a_N \to  b}\phi_{N, N-1}
 = d_N: = \Psi_{N-2}(b)^{-1} - T_{N-2}(b), 
\end{equation}
uniformly on $K$. The zeros and poles of $\Psi_{N-2}^{-s}$
strictly alternate,  with a pole at each end of the ordered list.
Its expansion at infinity is $z^{-1} + O(z^{-3})$. Applying the
residue argument of Lemma~\ref{lem:partial_fractions},  we have
$(\Psi_{N-2}^{-s})' < 0$,  including $\Psi_0^{-1} = 1/z$.
Thus $\Psi_{N-2}^{-1}$ is strictly monotone,  and its derivative has
sign $-s$ on $(a_{N-2}, b]$. 
The value of $\Psi_{N-2}^{-1}$ at the right endpoint is larger than its $\Psi_{N - 2}^{1/2}$-weighted mean when the function
is increasing, and smaller when it is decreasing. 
Therefore, the difference has sign $-s = (-1)^i$. Since the function $d_N$
never vanishes on $K$ and it is continuous, its absolute value has a positive minimum. Then, by the uniform convergence, we have the same sign for every
 tuple once the gap is small. For large $R = a_N$,
$$\frac{f_{N, N}}{f_{N, N-1}}
 \sim\frac{J_{-1/2}}{J_{1/2}f_{i, i}}R^s
$$
uniformly on $K$. This gives the sign $s = (-1)^{i + 1}$ for a
large gap. 

For $N = i + 2$,  first suppose the gap is small. The difference in period has sign $s = (-1)^i$,  and \eqref{eq:addition_comparison} shows that adding
the last parameter does not change it.
For a large gap,  put $b = a_{i + 1}$. The limit of collision gives
$$\lim_{a_N\downarrow b}\phi_{N, i} = T_i(b)-f_{i, i}. $$

Using \eqref{eq:penultimate_root_limit},  we see that this has sign
$-s$ whenever $b - a_i$ is sufficiently large. Here the sign is uniform. Fix such an earlier tuple and any $a_N > b$.
Choose $c \in (b, a_N)$ sufficiently close to $b$ that
$\phi_{N, i}(c)$ has sign $-s$. By
\eqref{eq:movement_comparison},  the sign is the same at the prescribed
last parameter.

For $N \ge i + 3$,  we have
$$\begin{aligned}
 \operatorname{sign}\phi_{N-1, i} = s
  & \Longrightarrow\operatorname{sign}\phi_{N, i} = s, \\
 \operatorname{sign}\phi_{N-2, i} = -s
  & \Longrightarrow\operatorname{sign}\phi_{N, i} = -s.
 \end{aligned}
$$
The first implication follows from \eqref{eq:addition_comparison}.
For the second,  we can use $\phi_{N, i} \to \phi_{N-2, i}$, as the last
two parameters approach one another,  and then we can apply the same argument
as above. 

Denote the bounds at level $M$ by
$\epsilon_i^{(M)}, R_i^{(M)}$,  and put
$$\epsilon_i^{(N)} = \min\{\epsilon_i^{(N-1)}, \epsilon_i^{(N-2)}\}, \qquad
 R_i^{(N)} = \max\{R_i^{(N-1)}, R_i^{(N-2)}\}. $$
One of the two implications gives the sign for the small gap,  and
the other gives the sign for the large gap.  This completes the
induction.  
Decreasing the first bound and increasing the second bound, if necessary, we may assume $0 < \epsilon_i < R_i$.
\end{proof}

\subsection{Degree on the fixed locus}

\begin{proposition}\label{prop:symmetric_degree}
The zero set of $\mathcal F_g|_{\mathcal B_g^{\mathcal R}}$ is
compact. For every relatively compact open neighbourhood
$Z_g\cap\mathcal B_g^{\mathcal R} \subset V \subset \mathcal B_g^{\mathcal R}$, 
$$\degTwo(\mathcal F_g|_{\mathcal B_g^{\mathcal R}}, V, 0) = 1, $$
where the codomain is $W_g^{\mathcal S}$.
\end{proposition}
\begin{proof}
By Theorem~\ref{thm:compact_zeros},  the set of zeros is compact.  For $g = 1$, the domain and codomain of the restricted map consist of one point.
Thus its degree is one.

For $g \ge 2$,  we choose the intervals $[\epsilon_i, R_i]$ one at a
time,  using Lemma~\ref{lem:uniform_gap_signs} with $N = g$. We begin with
$K_1 = \mathcal A_1$. At the $i$-th step,  the intervals already
chosen give a compact set $K_i \subset \mathcal A_i$ by
\eqref{eq:symmetric_gaps}.  Now fix
$$D: = \prod_{i = 1}^{g-1}[\epsilon_i, R_i].$$
At a zero,  Lemma~\ref{lem:symmetric_period_reduction} gives
$\phi_{g, i} = 0$ for every $i$.  Applying the gap signs in the same
order,  we get $\epsilon_i < x_i < R_i$. Hence
$V_0: = \Gamma(\operatorname{int}D)$ contains all zeros of the
restricted map and is relatively compact in the fixed locus.

Now take the isomorphism
$$L:W_g^{\mathcal S} \to \RR^{g-1}, \qquad
 (Lu)_i = u_{g + i}-u_{g + i-1}\quad(1 \le i < g), 
$$
and put
$\mathcal G = L\circ(\mathcal F_g|_{\mathcal B_g^{\mathcal R}})
\circ\Gamma$. Using \eqref{eq:log_period_map} and
\eqref{eq:symmetric_log_identification},  we have
\begin{equation}\label{eq:fixed_degree_coordinate_identity}
 \mathcal G_i(x) = (-1)^g\log\frac{f_{g, i + 1}(x)}{f_{g, i}(x)}.
\end{equation}
It follows that $\mathcal G_i$ has the same strict sign as
$$\psi_i(x) = (-1)^{g + i}
 \left(\frac{\epsilon_i + R_i}{2}-x_i\right) $$
on the faces $x_i = \epsilon_i$ and $x_i = R_i$. Therefore the
straight-line homotopy to $\psi$ does not vanish on the boundary.
Since $\psi$ has exactly one zero and this zero is regular,  we get
$$\degTwo(\mathcal F_g|_{\mathcal B_g^{\mathcal R}}, V_0, 0)
  = \degTwo(\mathcal G, \operatorname{int}D, 0) = 1.$$
Applying excision to $V\cap V_0$ proves the same result
for every neighbourhood $V$ in the statement.
\end{proof}

\subsection{Degree on the full chamber}

\begin{lemma}\label{lem:reflection_degree}
Let $E = E^+ \oplus E^-$ and $H = H^+ \oplus H^-$ be finite-dimensional
real vector spaces with $\dim E^\pm = \dim H^\pm$. Consider the involutions
$$
 \sigma(u, v) = (u, -v), \qquad \tau(\xi, \zeta) = (\xi, -\zeta).
$$
Suppose that $\Omega \subset  E$ is bounded,  open,  and invariant.
Let $f:\mathcal N \to  H\quad(\overline\Omega \subset \mathcal N = \operatorname{int}\mathcal N = \sigma(\mathcal N))$ be smooth on $\overline\Omega$,  with no zero at the boundary,  and suppose that
\begin{equation}\label{eq:reflection_degree_equivariance}
 f(\sigma x) = \tau f(x)\qquad(x \in \mathcal N).
\end{equation}
Then $f^+ : = f|_{\mathcal N \cap E^+ }$ takes values in $H^+ $. Putting
$\Omega^+  = \Omega \cap E^+ $,  we have
\begin{equation}\label{eq:reflection_degree_parity}
 \degTwo(f, \Omega, 0) = \degTwo(f^+ , \Omega^+ , 0).
\end{equation}
\end{lemma}
\begin{proof}
If $\Omega = \varnothing$ or $E^- = \{0\}$,  the equality follows at once.
Take Euclidean norms, which are invariant under the two involutions. Let
$\eta = \min_{\partial\Omega}|f| > 0$.  
The inclusion $\partial_{E^+ }\Omega^+  \subset \partial\Omega$ shows that an
equivariant change of uniform size less than $\eta$ leaves both
degrees unchanged.

Choose $\xi_0 \in  H^+ $ to be a regular value of $f^+ |_{\Omega^+ }$,
small enough that $|\xi_0| < \eta/4$; use $\xi_0 = 0$ if
$\Omega^+  = \varnothing$ or $H^+  = \{0\}$.
Its inverse image $Z^+  \subset \Omega^+ $ consists of finitely many
points. At each of these points the matrix of $Df$ is block diagonal.
The block on the positive eigenspace is invertible because the chosen
value is regular.
Identify $E^-$ with $H^-$ and choose a small $\lambda$
which is not a root of any of the polynomials $\det(A_z + \lambda I)$,
where $A_z$ is the block on the negative eigenspace at $z \in  Z^+ $. Then
$$
 h(u, v) = f(u, v)-(\xi_0, 0) + (0, \lambda v)
$$
has fixed zeros precisely at $Z^+ $ in $\Omega$. All these zeros are
regular,  and $\|h-f\|_ \infty < \eta/2$.

Now choose balls $V_i \subset \Omega,\quad \overline{V_i}\cap h^{-1}(0) = \{z_i\},\quad z_i \in Z^+$ around these
zeros so that these are disjoint and invariant and the closure of each set contains only its central zero in $Z^+ $.
The set
$$K = (h^{-1}(0)\cap\overline\Omega)\setminus\bigcup_i V_i $$
is compact and disjoint from $E^+ \cup\bigcup_i \overline{V_i}$.
If $K = \varnothing$,  put $\widetilde f = h$. Otherwise we can choose
nonnegative functions $\chi_j \in  C_c^ \infty(\mathcal U_j)$,  where
$$\mathcal U_j \subset 
 \Omega\setminus\left(E^+ \cup\bigcup_i \overline{V_i} \right), 
 \qquad \mathcal U_j\cap\sigma\mathcal U_j = \varnothing,  $$
such that the sets where these functions are positive,  and 
reflections of these sets, together cover $K$. Let $\mathcal O$ denote this union,  and consider
\begin{equation}\label{eq:equivariant_regularization_family}
 f_\theta(x) = h(x) + \sum_{j = 1}^J
 \bigl(\chi_j(x)\theta_j + \chi_j(\sigma x)\tau\theta_j\bigr), 
 \qquad \theta \in  H^J.
\end{equation}
Reflection interchanges the two terms,  so these maps
are equivariant.  Differentiating gives a positive
multiple of $I_H$ or $\tau$, and hence it is invertible. Therefore 
$$\mathcal M = \{(x, \theta) \in \mathcal O\times H^J:f_\theta(x) = 0\} $$
is a smooth manifold. Now applying Sard's theorem for the projection
$\mathcal M \to  H^J$,  there exist arbitrarily small parameters for which the zeros in $\mathcal O$ are regular. Choose one so that
$\|f_\theta-h\|_ \infty < \eta/2$,  and let
$\widetilde f = f_\theta$. Outside $\mathcal O$ there is no change.  

All zeros of $\widetilde f$ in $\Omega$ are now regular and finite in number. Every nonfixed zero has a distinct reflected zero,  so these
zeros contribute an even number to the degree. On the fixed subset,
$\widetilde f|_{\Omega^+ } = f^+ -\xi_0$. Counting the zeros modulo two,
we therefore have
\[
\degTwo(f, \Omega, 0) = \#Z^+ \pmod2
  = \degTwo(f^+ , \Omega^+ , 0). 
\qedhere
\]
\end{proof}

The following fact is well-known. 
See, for instance, \cite{deimling}. 

\begin{fact}\label{fct:degree} Let $\Omega\subset\mathbb{R}^n$ be a bounded open set and 
$f:\overline{\Omega}\to\mathbb{R}^n$ be a continuous map such that 
$f(x)\ne 0$ for all $x\in\partial\Omega$. 
If $\degTwo (f,\Omega,0)=1$, then there exists at least one $x\in\Omega$ such that $f(x)=0$.
\end{fact}

\begin{theorem}\label{thm:full_degree}
For each $g \ge 1$,  one can choose an $\mathcal R$-invariant open set
$U_g$,  with $Z_g \subset  U_g \subset \mathcal B_g$,  such that
the period map has no zeros on its boundary and
$$\degTwo(\mathcal F_g, U_g, 0) = 1. $$
If $V\subset\mathcal B_g$ is any relatively compact open neighbourhood of $Z_g$, then $\degTwo(\mathcal F_g,V,0)=1$. 
In particular, $Z_g\neq\varnothing$.
\end{theorem}

\begin{proof}
By Proposition~\ref{prop:symmetric_degree} and Fact~\ref{fct:degree}, $Z_g$ is nonempty. 
It is compact by Theorem~\ref{thm:compact_zeros}.
Now the equivariance shows that it is invariant. Taking a
sufficiently small neighbourhood $U_g$ of $Z_g$,  we obtain
an open set (which is invariant) whose closure is compact and lies in
$\mathcal B_g$. The boundary contains no zero of $\mathcal{F}_g$.

Now use $\rho^* = (j/(2g))_{j = 1}^{2g-1}$ as the origin. The reflection
then takes the form $(\sigma v)_j = -v_{2g-j}$. Counting the coordinates
gives $g-1$ and $g$ for the dimensions of the positive and negative
eigenspaces. For $\mathcal S$ on $W_g$,  a vector in the positive
eigenspace has symmetric coordinates subject to one relation,  namely
that their sum is zero. A vector in the negative eigenspace has
antisymmetric coordinates,  whose sum is already zero. Thus the
dimensions are the same.
By Lemma~\ref{lem:analytic_periods} the map is smooth. We have the
required equivariance,  so Lemma~\ref{lem:reflection_degree} applies.
Using Proposition~\ref{prop:symmetric_degree},  we obtain
$$\degTwo(\mathcal F_g, U_g, 0) = \degTwo\bigl(\mathcal F_g|_{\mathcal B_g^{\mathcal R}}, U_g\cap\mathcal B_g^{\mathcal R}, 0\bigr) = 1. $$
Let $V$ be as in the statement, and choose
$Z_g \subset  W \subset  V\cap U_g$. We apply the excision to this neighbourhood to get the same degree.
\end{proof}

\section{Construction of the two-ended immersion}
\label{sec:construction}

\subsection{Existence of period zeros for negative parameters}
By Theorem~\ref{thm:full_degree},  choose a relatively compact open
neighbourhood $U_g$ of $Z_g$ on which the period map has degree one.

\begin{proposition}
\label{prop:negative_a_zeros}
For every $g\, \geq \, 1$,  there is $\epsilon_g\, > \, 0$ such that, 
for each $ - \epsilon_g\, < \, a\, < \, 0$,  some $\rho_a\,  \in \, U_g$
satisfies $\mathcal F_{g, \, a}(\rho_a)\,  = \, 0$.
\end{proposition}
\begin{proof}
Put $K\,  = \, \overline U_g \subset \mathcal B_g$.
Using Lemma~\ref{lem:analytic_periods},  we have
$$
 A_k(\rho), \ B_k(s, \, \rho)\, \geq \,  m\, > \, 0
 \qquad(\rho \in  K, \ |s|\, \leq \, \eta_g, \ 0\, \leq \,  k\, < \, 2g)
$$
for some $m, \, \eta_g\, > \, 0$. Hence $\mathcal F_{g, \, s}$ is defined
on a neighbourhood of $K$. As $s \to 0$,  these maps converge uniformly
on $K$ to $\mathcal F_g$.
Since $\mathcal F_g$ has no zero on $\partial U_g$,  we have
$$
 \delta_g\, : = \, \min_{\rho \in \partial U_g}\|\mathcal F_g(\rho)\|\, > \, 0.
$$
Now choose $0\, < \, \epsilon_g\, < \, \eta_g$ so that
$$
 \sup_{\rho \in  K}\|\mathcal F_{g, \, s}(\rho) - \mathcal F_g(\rho)\|
       \, < \, \delta_g/2\qquad(|s|\, < \, \epsilon_g).
$$
For $ - \epsilon_g\, < \, a\, < \, 0$,  the homotopy
$H_a(t, \, \rho)\,  = \, \mathcal F_{g, \, ta}(\rho)$ satisfies
$\|H_a(t, \, \rho)\|\, > \, \delta_g/2$ on $[0, \, 1]\times\partial U_g$.
By homotopy invariance and Theorem~\ref{thm:full_degree},  we get
$$
 \degTwo(\mathcal F_{g, \, a}, \, U_g, \, 0)
   \,  = \, \degTwo(\mathcal F_g, \, U_g, \, 0)\,  = \, 1.
$$
Thus $\mathcal F_{g, \, a}$ has a zero in $U_g$.
\end{proof}

\subsection{From conjugate periods to the immersion}
\label{subsec:immersion}
Fix $a \in ( - \epsilon_g, \, 0)$. By Proposition~\ref{prop:negative_a_zeros},
choose $\rho\,  = \, \rho_a \in  U_g$ with
$\mathcal F_{g, \, a}(\rho)\,  = \, 0$.
Recall that $\overline M_\rho$ is the smooth compactification of
$y^2\,  = \, zf_1f_2$ in \eqref{eq:polynomial_curve}.
The points over $0$ and $ \infty$ are $P_0$ and $P_ \infty$.
Set
$$
 M\,  = \, \overline M_\rho\setminus\{P_0, \ P_ \infty\}, 
$$
and put
$$
 \kappa\,  = \, (AB)^{ - 1/2}, \quad C\,  = \, \sqrt{B/A}, \quad
 \omega^ + \,  = \, A^{ - 1}\alpha_\rho, \quad
 \omega^ - \,  = \, B^{ - 1}\beta_{a, \, \rho}.
$$
Here $A$,  $B$,  and the half-periods are evaluated at $(a, \, \rho)$.
By the normalised period equations,  we have
\begin{equation}\label{eq:conjugate_closed_periods}
  \int_{\gamma_k}\omega^ + 
 \,  = \, \overline{ \int_{\gamma_k}\omega^ - }
 \qquad (0\, \leq \,  k\, < \, 2g).
\end{equation}
The representatives $\widehat\gamma_k \subset  M$ used in
\eqref{eq:closed_half_periods},  together with a small loop $\ell_0$
around $P_0$,  generate $H_1(M;\, \ZZ)$. Since
$ \int_{\ell_0}\omega^\pm\,  = \, 2\pi i\operatorname{Res}_{P_0}\omega^\pm\,  = \, 0$, 
\eqref{eq:conjugate_closed_periods} holds for every closed curve in $M$.

Now define
\begin{equation}\label{eq:normalized_weierstrass_data}
 \eta\,  = \, \kappa\frac{z - a}{z}\, dz, \qquad
 G\,  = \, C\frac{zf_1}{(z - a)y}.
\end{equation}
Using $C\kappa\,  = \, A^{ - 1}$,  $\kappa/C\,  = \, B^{ - 1}$,  and
$y^2\,  = \, zf_1f_2$,  we get $G\eta\,  = \, \omega^ + $ and
$G^{ - 1}\eta\,  = \, \omega^ - $. Hence the coordinate forms are
\begin{equation}\label{eq:weierstrass_coordinate_forms}
 \Phi_1\,  = \, \frac{\omega^ - - \omega^ + }{2}, \qquad
 \Phi_2\,  = \, \frac{i(\omega^ - + \omega^ + )}{2}, \qquad
 \Phi_3\,  = \, \eta.
\end{equation}
By \eqref{eq:conjugate_closed_periods},  the horizontal periods are purely
imaginary. For the height differential,  we have
$\eta\,  = \, \kappa\, dz - \kappa a\, dz/z$,  where $\kappa, \, a \in \RR$.
For every closed curve $\gamma \subset  M$,
$ \int_\gamma dz/z \in 2\pi i\ZZ$. Thus the height periods also have zero
real part,  and
$$
 X(q)\,  = \, \operatorname{Re} \int_{q_*}^q(\Phi_1, \, \Phi_2, \, \Phi_3)
$$
is single-valued.

We use the following convention for the order of an end:
\begin{equation}\label{eq:end_order_definition}
 d\,  = \, \max_{1\, \leq \,  j\, \leq \, 3}p_j - 1, 
\end{equation}
where $p_j$ is the pole order of $\Phi_j$; see
\cite[\S1,  equation~(1-6)]{fujimoriangel2016}.

\begin{proposition}
\label{prop:geometric_conclusion}
The data in \eqref{eq:normalized_weierstrass_data} define a complete
minimal immersion with two ends,  one catenoidal and one Enneper-type end of order three. Its total curvature
is $ - 4\pi(g + 2)$.
\end{proposition}
\begin{proof}
The coordinate forms give the null curve and their real periods vanish.  Further, the
induced metric is 
\begin{equation}\label{eq:weierstrass_metric}
 ds\,  = \, \frac{|G| + |G|^{ - 1}}2\, |\eta|.
\end{equation}
At a nonzero branch value $r_j$,  we use $z - r_j\,  = \, t^2$ as co-ordinate.  Then $\eta$ has a simple zero,  and $G$ has a simple zero or pole
according as $j$ is odd or even. At each of the two unramified
points over $a\, < \, 0$,  $\eta$ has a simple zero and $G$ a simple
pole. 

At all these points, $G\eta$ and $G^{- 1}\eta$ are holomorphic, and one is nonzero.  At every other point of $M$,  both $G$ and $\eta$
are finite and nonzero. Hence the coordinate forms are holomorphic and have no
common zero. Therefore they define a minimal immersion.

At $P_0$ take $z=s^2$. Then $G$ has a simple zero, $\eta$ has a simple pole with residue $-2\kappa a\neq 0$, and $G^{-1}\eta$ has a double pole. 
Thus $d=1$ and the logarithmic growth is nonzero, so the end is catenoidal. 
At $P_\infty$ take $z=s^{-2}$. Then $G$ has a simple zero and $\eta$ a pole of order three, so $G^{-1}\eta$ has a pole of order four and $d=3$. 
In both cases $|G^{-1}\eta|$ has a pole of order at least two, so the metric is complete.

The poles of $G$ are the points over $r_2, \, r_4, \, \ldots, \, r_{2g}$
and the two points over $a$. All are simple. Hence $\deg G\,  = \, g + 2$.
Using the Gauss-Bonnet area formula,  we get
\[
  \int_M K\, dA\,  = \, - 4\pi\deg G\,  = \, - 4\pi(g + 2).
\qedhere
\]
\end{proof}

\subsection{Rescaling the data}
\begin{proof}[Proof of Theorem~\ref{thm:main}]
Fix $a\, < \, 0$ and choose $\rho_a$ as in
Proposition~\ref{prop:negative_a_zeros}. Set
$$\begin{gathered}
 L\,  = \, - a\, > \, 0, \qquad w_{\rm old}\,  = \, \frac{zf_1}{y}, \\
 z\,  = \, L\zeta, \qquad w_{\rm old}\,  = \, \sqrt L\, w, \qquad
 t_j\,  = \, \frac{r_j}{L}\quad(1\, \le \,  j\, \le \, 2g).
\end{gathered}
$$
Now $w_{\rm old}^2\,  = \, zf_1/f_2$,  so the new curve is
\eqref{eq:main_curve},  with $z$ replaced by $\zeta$ and
$0\, < \, t_1\, < \, \cdots\, < \, t_{2g}$. The new data are 
$$ G\,  = \, \frac{(C/\sqrt L)w}{\zeta + 1}, \qquad \eta\,  = \, \kappa L\frac{\zeta + 1}{\zeta}\, d\zeta.
$$
After a homothety by $1/(\kappa L)$ and renaming $\zeta$ as $z$,
we get \eqref{eq:main_data},  with $c\,  = \, C/\sqrt L\, > \, 0$. 
The theorem now follows from Proposition~\ref{prop:geometric_conclusion}.
\end{proof}
\medskip 

\begin{remark}
We compare our data with those of \cite[Example~4.1]{fujimoriangel2016}.
There the coordinate forms are $(1-G^2,\, i(1+G^2),\, 2G)\,\eta_{\rm FS}$ with
$$
 G=\frac{cw}{z+1}, \qquad \eta_{\rm FS}=\frac{(z+1)^2}{zw}\,dz,
$$
so the height differential is $2G\eta_{\rm FS}=2c(z+1)\,dz/z$. 
After a homothety by $1/(2c)$, these forms become those of Theorem~\ref{thm:main}.

In \cite{fujimoriangel2016} the smallest positive branch value is fixed as $t_1=1$. 
This is an additional restriction, since the scale of $z$ is already fixed by the point $z=-1$. 
Here we leave $t_1$ free and obtain surfaces for all sufficiently small $a<0$, with $t_1=r_1/|a|$.
\end{remark}

\begin{figure}[htbp] 
\begin{center}
\begin{tabular}{ccc}
  \includegraphics[width=.30\linewidth]{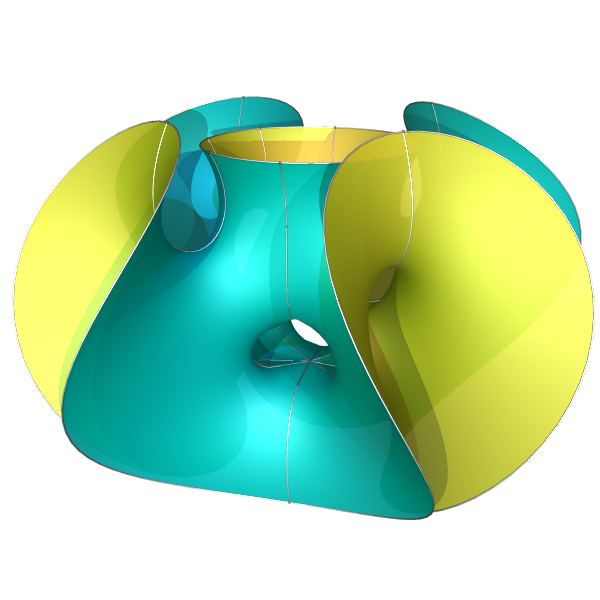}  & 
  \includegraphics[width=.30\linewidth]{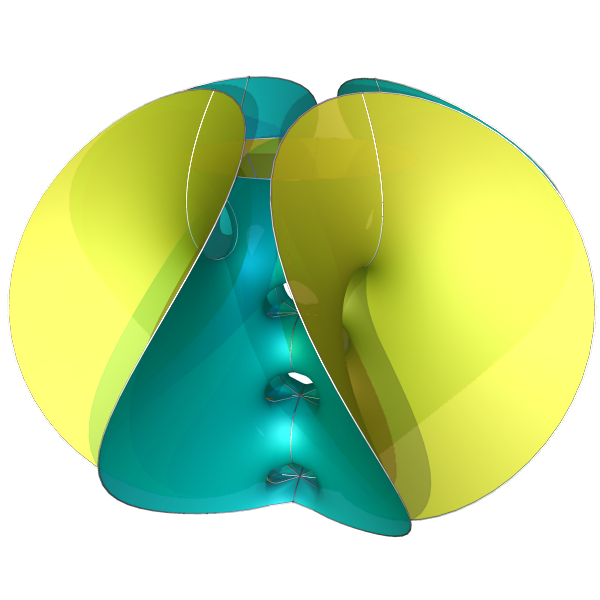}  & 
  \includegraphics[width=.30\linewidth]{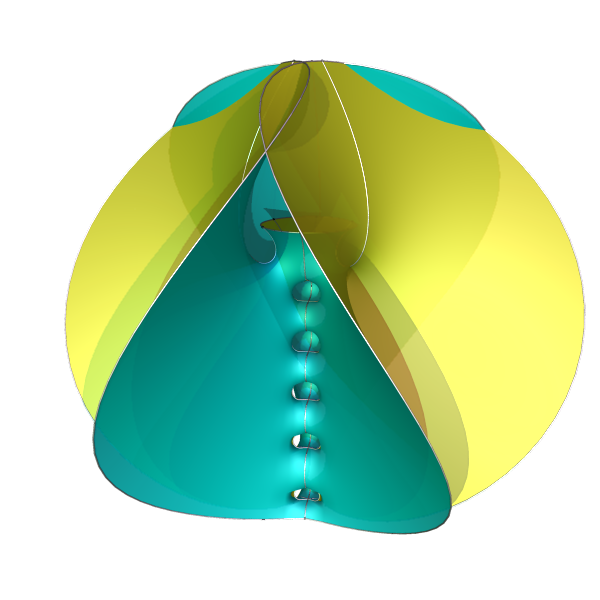} \\
 $(g, \mu) = (1, 3)$  &  $(g, \mu) = (3, 3)$  &  $(g, \mu) = (5, 2)$ 
\end{tabular}
\caption{Generalised Angel surfaces.}
\label{fg:gen}
\end{center}
\end{figure}

\begin{remark}
Let $\mu$ be a positive integer. Replacing \eqref{eq:main_curve} by
$$
 w^{\mu + 1} = z\, 
       \left(\frac{\prod_{j = 1}^g(z - t_{2j - 1})}
            {\prod_{j = 1}^g(z - t_{2j})}
\right)^\mu
$$
gives a Riemann surface of genus $g\mu$. The same Weierstrass data may
give a one-parameter family of minimal surfaces for each $g$ and $\mu$.
We have solved the period problem numerically for $g\, \le \, 5$ and
$\mu\, \le \, 3$. See Figure~\ref{fg:gen}. 

For $\mu\, \ge \, 2$,  the degree of the Gauss map
$$
\deg (G) = (g + 1) \mu + 1
$$
is greater than the minimum for a two-ended surface of genus $g\mu$.
\end{remark}

\begin{remark}\label{remlimit}
For every genus $g$ and every sufficiently small $a\, < \, 0$,
Proposition~\ref{prop:negative_a_zeros} gives a surface.
Since $\rho_a \in U_g$ and $\overline U_g \subset \mathcal B_g$ is compact,
$r_1$ is bounded away from zero. Thus $t_1\,  = \, r_1/|a| \to \infty$
as $a \to 0^ - $.
Our numerical experiments indicate that, for $a<0$, surfaces exist for every
$t_1 \in (0, \, \infty)$ and every $g$. As Weber pointed out
\cite{weber2018vlog},  for large $t_1$ the surface appears as a
Chen--Gackstatter surface of genus $g$ with a tiny catenoidal end
attached (see the left column of Figure~\ref{fg:angel}). For $t_1$ close
to zero,  it appears as a Chen--Gackstatter surface of genus $(g - 1)$
with a tiny handle and a catenoidal end attached
(see the right column of Figure~\ref{fg:angel}).
\end{remark}

\begin{figure}[htbp] 
\begin{center}
\begin{tabular}{cc}
  \includegraphics[width=.30\linewidth]{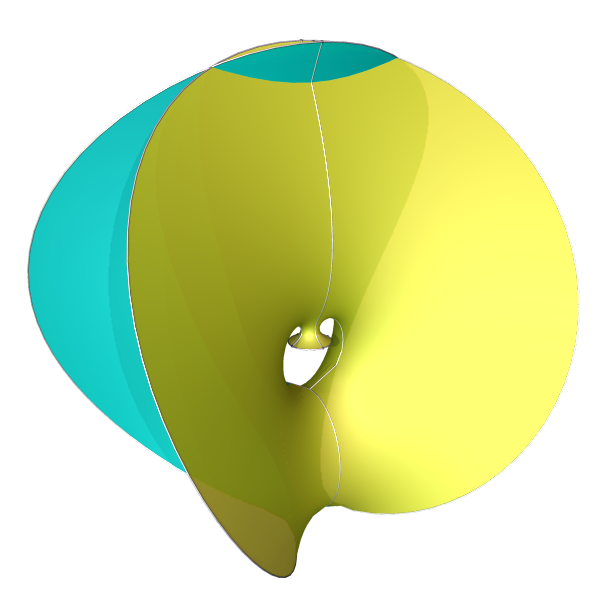}  & 
  \includegraphics[width=.30\linewidth]{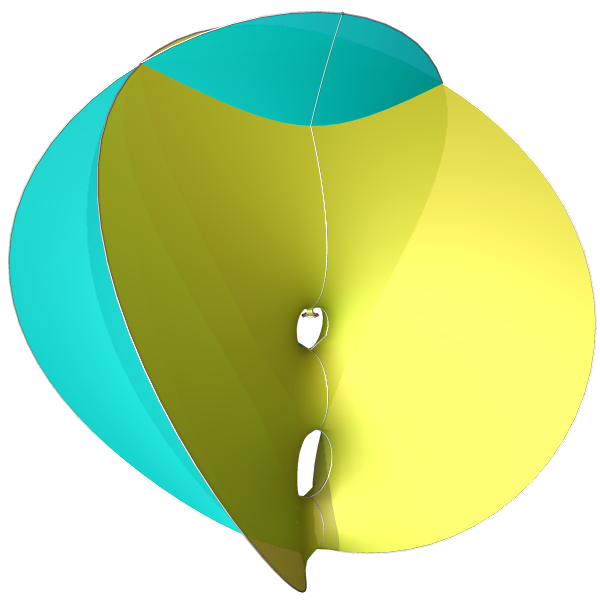} \\
 genus $1$  &  genus $2$  
\end{tabular}
\caption{Numerical renderings of Angel surfaces with $a>0$ of genus $1$
(left, $t_1=20$) and genus $2$ (right, $t_1=40$).}
\label{fg:positive}
\end{center}
\end{figure}

\begin{remark}
The sign of $a$ plays no role in the proof of Proposition~\ref{prop:negative_a_zeros}, so $\mathcal F_{g,a}$ also has a zero $\rho_a\in U_g$ for every sufficiently small $a>0$. 
After decreasing $\epsilon_g$ we may assume $a<r_1$, and the rest of the argument applies without change. Rescaling by $z=a\zeta$ and renaming $\zeta$ as $z$, we obtain Angel surfaces of genus $g$ with
$$
 G=\frac{cw}{z-1}, \qquad \eta=\frac{z-1}{z}\,dz, \qquad
 1<t_1<\cdots<t_{2g},
$$
where $w$ is as in \eqref{eq:main_curve} and $t_j=r_j/a$ (in particular, $t_{2g}=1/a$). 
The residue of $\eta$ at $P_0$ has the opposite sign, so the catenoidal end opens in the opposite vertical direction. 
Since $\rho_a\in U_g$, the value $r_1$ is bounded away from zero as in Remark~\ref{remlimit}, and hence $t_1=r_1/a\to\infty$ as $a\to 0^+$ for these surfaces.
Our numerical experiments indicate a difference between the two signs.
For $a<0$ surfaces seem to exist for every $t_1\in(0,\infty)$ (see Remark~\ref{remlimit}), whereas for $a>0$ they seem to exist only when $t_1$ is greater than some positive constant depending on $g$, which is approximately $6$ for $g=1$.
See Figure~\ref{fg:positive}.
\end{remark}

\section*{Statements and Declarations}

\noindent
\textbf{Funding.}
The third author was partially supported by JSPS Grant-in-Aid for Scientific Research (C) 25K06977.

\medskip
\noindent
\textbf{Competing interests.}
The authors have no relevant financial or non-financial interests to disclose.

\medskip
\noindent
\textbf{Data availability.}
No datasets were generated or analysed during the current study.
The numerical computations serve only to illustrate the results and to support the observations in Section~\ref{sec:construction}.  
They are not used in the proofs.

\end{document}